\documentclass[12pt,a4paper,leqno,tikz, border=3mm]{amsart}
\usepackage[cp 1250]{inputenc}
\usepackage[T1]{fontenc}
\usepackage{amscd}
\usepackage{a4wide}

\usepackage{array}
\usepackage{longtable}
\usepackage{url}
\usepackage{enumerate}
\usepackage{amsmath,amssymb,amsthm,amsfonts}
\usepackage{tikz,pgf}
\usepackage{graphicx}
\usepackage{tikz-cd}
\usetikzlibrary{arrows.meta}

\usepackage{mathtools}
\usetikzlibrary{arrows, decorations.pathmorphing}
\usepackage{ifthen}
\newcommand{\mymarginpar}[1]{%
	\marginpar{\ifthenelse{\isodd{\arabic{page}}}{\flushleft 
			#1}{\flushright #1}}}

\numberwithin{equation}{section}

\usepackage{hyperref}
\hypersetup{
	colorlinks,
	citecolor=black,
	filecolor=black,
	linkcolor=blue,
	urlcolor=magenta
}
\newtheorem{thm}{\sc Theorem}
\newtheorem{lemma}[thm]{\sc Lemma}

\newtheorem{cor}[thm]{\sc Corollary}

\theoremstyle{definition} 
\newtheorem{defi}[thm]{\sc Definition}
\newtheorem{ex}[thm]{\sc Example}
\newtheorem{rem}[thm]{\sc Remark}
\newtheorem{assump}[thm]{\sc Assumptions}
\newcommand{\A}{\mathcal A}
\newcommand{\B}{\mathbb B}
\newcommand{\bdot}{\boldsymbol{\cdot}}
\newcommand{\C}{\mathbb C}
\newcommand{\CH}{{\mathrm Ch}}
\newcommand{\CK}{\mathcal K}
\newcommand{\dg}{\dagger}
\newcommand{\e}{\epsilon}
\newcommand{\F}{\mathcal{F}_{bam}(\I)}

\newcommand{\I}{\mathtt{I}}
\newcommand{\inc}[1]{{\rm Inc}(#1)}
\newcommand{\IN}{\mathbb{N}}

\newcommand{\N}{\mathbb{N}}
\renewcommand{\O}{\mathcal O}

\newcommand{\x}{\mathfrak{a}}

\newcommand{\Z}{\mathbb Z}

\title{Graph algebras related to 
	Boolean-antimonotone creators}

\author{Anna Kula}
\address{AK: Instytut Matematyczny, Uniwersytet Wroc{\l}awski, pl. Grunwaldzki 2/4, 50-384 Wroc{\l}aw, Polska}
\email{anna.kula@math.uni.wroc.pl} 

\author{Jack Spielberg}
\address{JS: School of Mathematical and Statistical Sciences, Arizona State University, Tempe, AZ 85287-1804, United States}
\email{spielberg@asu.edu} 

\author{Janusz Wysocza\'{n}ski}
\address{JW: Instytut Matematyczny, Uniwersytet Wroc{\l}awski, pl. Grunwaldzki 2/4, 50-384 Wroc{\l}aw, Polska}
\email{janusz.wysoczanski@math.uni.wroc.pl} 

\date{November 25, 2026}

\thanks{AK and JW acknowledge the support of the EU Staff Exchange project 101086394 "Operator Algebras That One Can See" and the University of Warsaw Thematic Research Programme "Quantum Symmetries". AK and JW would like to thanks to Piotr Hajac for the invitation to joint this project.}

\begin{document}
	
\begin{abstract}
	We study the $C^*$-algebras generated by families of partial isometries namely creation and anihilation operators on the discrete boolean-antimonotone Fock space, associated with a given partially-ordered index set. We show that if the index set has a tree structure the $C^*$-algebras  are either isomorphic to full corners of graph algebras or to their extensions by the compact operators. This enables us to deduce many of the properties of the $C^*$-algebras in question. Our approach relies on a simplification of the  ultragraph construction, which allows us to explore simultaneously both the Exel-Laca and graph algebra approaches in the case of infinite index sets. 
\end{abstract}

\maketitle

\setcounter{tocdepth}{1}
\tableofcontents

\section{Introduction}
In quantum mechanics, creation operators, which add a particle to a system, and annihilation operators, which remove one, describe the basic rules governing the universe at the microscopic level. 
Depending on the species of particles under consideration (e.g., photons or electrons), these operators act on either boson  or fermion Fock spaces. 
Remarkably, the $C^*$-algebras generated by these creation and annihilation operators -- namely, the CCR algebra and the CAR algebra, respectively -- exhibit radically different structural features. The CCR algebra is simple, non-separable, and non-AF, whereas the CAR algebra is a UHF algebra of type $2^\infty$ (and is, in particular, AF). 

Another prominent example of the Fock model, although purely theoretical in nature, is the \emph{full (or free) Fock space}, which again comes naturally equipped with creation and annihilation operators. In 1980, D. Evans \cite{evans1980} observed that $\A_{free}(n)$, the $C^*$-algebra generated by $n\in \N \cup \{\infty\}$ creation operators on the free Fock space, is isomorphic to the Cuntz algebra $\mathcal{O}_n$ for $n=\infty$, or to its extension by the compact operators $\mathcal{T} \mathcal{O}_n$ when $n$ is finite. The Cuntz algebras \cite{cuntz1977} are universal $C^*$-algebras generated by $n$ isometries whose range projections are pairwise orthogonal, and sum to the identity if $n < \infty$. Evans' observation not only provided a {spatially free} realization of $\A_{free}(n)$, but also allowed to deduce many of its fundamental properties: in particular, $\A_{free}(\infty)$ is separable, simple, nuclear, purely infinite, and is not an inductive limit of type I $C^*$-algebras. 

The free Fock space reemerged and gained widespread prominence when Voiculescu introduced the framework of free independence in 1983, demonstrating that creation operators on the free Fock space constitute a natural model for free independence. In subsequent years, inspired by Voiculescu's groundbreaking work, numerous other notions of noncommutative independence were introduced and investigated. These began with the five \emph{quasi-universal} independences classified by Muraki \cite{muraki-universal} -- namely tensor, free, Boolean \cite{speicher-woroudi}, 
monotone \cite{muraki-monotone}, and antimonotone independence -- and expanded to include BM-independence \cite{Wys2007, Wys2010}, $\Lambda$-independence \cite{mlotkowski} also known as $\epsilon$-independence \cite{Speicher-Wysoczanski2016}, conditional freeness \cite{BLS1996},  bi-freeness \cite{Voiculescu 2016} and $V$-independence \cite{dacko2019}, among others. In many cases, the canonical creation operators on the corresponding Fock space are independent in one of the aforementioned senses (see, e.g., \cite[Theorem 5.1]{muraki-monotone}).

Given the diverse family of Fock spaces associated with various noncommutative independences, it is natural to investigate the structural properties of the $C^*$-algebras generated by their respective creation operators. This problem was recently addressed  by Crismale, Del Vecchio, and Rossi \cite{cdr} for creation operators on the (strongly) monotone Fock space. The designation ``(strongly) monotone'' stems from the fact that the basis of this Fock space is indexed by strictly increasing tuples of integers. The resulting  $C^*$-algebra generated by these monotone creation operators was shown to be simple, AF, and traceless. 

A variant known as the \emph{weakly} monotone Fock space was  introduced in \cite{Wys2005}. The primary distinction, comparing to the free case, is that the basis of the weakly monotone Fock space is indexed only by non-decreasing (or weakly increasing) tuples. The algebra generated by weakly monotone creation operators was subsequently investigated in \cite{GW2025} and \cite{cdrw}, revealing -- much like the free case -- intimate connections to some generalizations of Cuntz algebras. Before recalling the results from these papers let us recall that the generalization of Cuntz algebras has unfolded across several historic stages.

In 1980,  Cuntz and Krieger  \cite{CK1980} extended the class of Cuntz algebras to a family of $C^*$-algebras generated by partial isometries. These \emph{Cuntz-Krieger algebras} are universal $C^*$-algebras generated by a finite family of non-zero partial isometries $\{s_i : i=1, \ldots,n\}$ with mutually orthogonal range projections satisfying the relation
\begin{equation}\label{eq_ck2}
	s_i^* s_i = \sum_{j=1}^n A_{ij} s_j s_j^*, 
\end{equation}
where $A=(A_{ij}) \in M_n(\{0,1\})$. It was subsequently realized that the matrix $A$ can be interpreted as the adjacency matrix of a finite directed graph, with  condition \eqref{eq_ck2} being translated to
\begin{equation}\label{eq_ck2bis}
	p_v = \sum_{e \in s^{-1}(v)} s_e s_e^*,
\end{equation}
where $p_v$ is the source projection of $s_e$ for any edge $e$ ending in $v$, and the summation runs over all edges originating from $v$. Extending this definition to infinite graphs introduced significant analytical obstacles concerning the convergence of the potentially infinite sum in \eqref{eq_ck2bis}. Broadly speaking, this challenge was overcome via two distinct approaches: In 1999, Exel and Laca isolated a condition derived from \eqref{eq_ck2} that remains meaningful even when the matrix $A$ is infinite-dimensional, thereby defining what are now known as \emph{Exel-Laca algebras} (see Definition \ref{def_exel_laca}). Alternatively, in 2000, Fowler, Laca, and Raeburn \cite{FLR2000} proposed an approach wherein the Cuntz-Krieger relation \eqref{eq_ck2bis} is maintained exclusively at vertices emitting a finite (but non-zero) number of edges. This formulation yielded the standard class of directed graph $C^*$-algebras (see Definition \ref{defi_ck}). 

\medskip
We are now in a position to return to the problem of characterizing the structural properties of creation operator algebras. In \cite{GW2025}, Griseta and the third-named author demonstrated that the $C^*$-algebra of weakly monotone creation operators, denoted by $\A_{wm}$, over a finite index set $\{1,2,\ldots,n\}$ is a quotient of a suitable Cuntz-Krieger algebra. Therefore this result can also be interpreted as an isomorphism of $\A_{wm}$ to a quotient of the related graph $C^*$-algebra $C^*(E)$. Notably, the graph $E$ is constructed from the index set by adjoining an additional vertex (say, $0$) and connecting every pair $(i,j)$ with with a directed edge $i\to j$  whenever $i \ge j$, under the convention that $j \ge 0$ for all $j=1,\ldots,n$. Concurrently, the $C^*$-algebra of weakly monotone creation operators over an infinite index set $\I=\Z$ or $\I=\N$ was shown in \cite{cdrw} to be $*$-isomorphic to the Exel-Laca algebra associated with the infinite matrix $A\in M_{\I}(\{0,1\})$ indexed by $\I$, where $A_{ij}=1$ if and only if $i \ge j$. Here, the structure of the algebra $\A_{wm}(\I)$ varies considerably depending on the choice of the index set: when $\I=\N$, $\A_{wm}(\N)$ is of type I \cite[Corollary 3.13]{cdrw}, whereas for the doubly-infinite index set $\I=\Z$, the algebra $\A_{wm}(\Z)$ fails to be of type I \cite[Corollary 2.6]{cdrw}. Finally, in \cite[Section 3.2]{cdrw}, Crismale et al.\ examined creation operators on the weakly \emph{antimonotone} Fock space with $\I=\N$, proving that this algebra is likewise not of type I.
	
\medskip
In the present paper, we continue and generalize this line of investigation. More precisely, in Section 3 we introduce the Fock space associated with Boolean-antimonotone independence, which serves as the antimonotone version to the independence introduced in \cite{Wys2007,Wys2010}. Here, the index set $\I$ is assumed to be countable and partially ordered. The orthonormal basis of the Boolean-antimonotone Fock space consists of simple tensors indexed by non-decreasing chains of indices. We define canonical creation and annihilation operators on the Boolean-antimonotone Fock space and investigate the $C^*$-algebra they generate. In the special case where $\I=\N$ is linearly ordered, this framework recovers the weakly antimonotone Fock space studied in \cite[Section 3.2]{cdrw}. We show that $\A(\I)$, the C$^*$-algebra of creators on the Boolean-antimonotone Fock space indexed by the poset $\I$, is always a quotient of the Toeplitz-Exel-Laca algebra (Lemma \ref{lem_bam_el1-3}). 

The next section is devoted to the question whether the algebra $\A(\I)$ is isomorphic to an Exel-Laca algebra. In general this is not the case (Example \ref{ex_noEL4}). However, when the index set is a countable, locally finite, leafless, rooted tree equipped with the out-orientation, we establish a close connection: for linearly ordered index set $\I=\N$, the result of \cite{cdrw} is recovered, whereas for non-linearly ordered index sets, the relationship holds up to an extension by the compact operators (Theorem \ref{thm_exel_laca}). 

Next, in Section \ref{sec_meagre_graph}, we relate these (infinite-dimensional) Exel-Laca algebras to graph $C^*$-algebras via a compression (Theorem \ref{thm_full_corner}). Rather than employing the construction from \cite{kmst}, we introduce a \emph{meagre graph} (definition \ref{def_meagre-graph}) whose vertex set coincides exactly with the index set $\I$. The resulting connection between the algebra of Boolean-antimonotone creation operators and the graph $C^*$-algebra (Corollary \ref{cor_full_corner}) enables us to deduce several structural properties of $\A(\I)$ in Section \ref{sec_properties}; specifically, we show that $\A(\I)$ is neither simple, nor purely infinite, nor of type I. Additionally, we explicitly compute its $K$-theory (Theorem \ref{thm k theory}). This extends the results from \cite{cdrw} even for linearily ordered sets.    
	
\section{Preliminaries}
In this section we recall basic notions related to directed and undirected graphs.  We gather necessary definitions and facts about different C$^*$-algebras associated to (possibly infinite, but countable) graphs. For more on graph algebras we refer the reader to \cite{raeburn}. Note however, that Raeburn uses the "opposite" convention, where $s_e^*s_e = p_{s(e)}$, while we use the "edge" convention: $s_e^*s_e = p_{r(e)}$. The edge convention is also used, in particular, in \cite{BHRS}, \cite{FLR2000}.

\subsection{Directed graphs} 
\label{sec_graphs}
	A \emph{(directed) graph} $E=(E^0,E^1,r,s)$ consists of a countable set of vertices $E^0$, a countable set of edges $E^1\subset E^0\times E^0$ and two functions: $s:E^1\to E^0$ (the source map) and $r:E^1\to E^0$ (the range map), associating to an edge its source and range, respectively. We assume the graphs have no multiple edges. 
	A graph $E$ is called \emph{row-finite}  if each vertex emits at most finitely many edges (that is, $|s^{-1}(v)|<\infty$ for any $v\in E^0$). A graph $E$ is called \emph{locally finite} if each vertex emits and receives at most finitely many vertices.
	
	A vertex that receives no edges is called a \emph{source}. A vertex that emits no edges is called a \emph{sink}. A vertex is called \emph{regular} if it is neither a sink nor an infinite emitter: $0<|s^{-1}(v)|<\infty$. An edge $e\in E^1$ is called a \emph{loop based at} $v\in E^0$ if $r(e)=s(e)=v$. 
	
	A {\em finite path} in a directed graph $E$ is a finite sequence of edges $\alpha=e_1e_2\ldots e_n$, $n>0$, such that $r(e_k)=s(e_{k+1})$ for all $k\in \{1,2,\ldots, n-1\}$. The {\em length of a path} $\alpha=e_1\ldots e_n$ is the number of edges in the sequence, denoted $|\alpha|$. By convention, vertices are considered to be paths of length $0$. The set of paths of length $n\geq 0$ is denoted by $E^n$ and the set of all finite paths is denoted by $E^*$. Note that the range and the source maps can be extended to $E^n$ for all $n\geq 0$ and to $E^*$. Indeed, if $\alpha:=e_1e_2\ldots e_n$ is a finite path of length $n$, then $r(\alpha):=r(e_n)$ and $s(\alpha):=s(e_1)$. 
	
	A path $\alpha$ is called a \emph{cycle} (or a \emph{circuit}, \cite[Section 12]{exellaca}) if $|\alpha| \geq 1$, $r(\alpha) = s(\alpha)$ and $s(\alpha_i) \neq s(\alpha_j )$ for $i \neq j$. Note that loops are cycles of length 1. A cycle in a graph algebra \emph{has an exit} if a vertex on the cycle emits an edge that is not part of the cycle itself. A cycle is called \emph{terminal} if it has no exit. 
	
	\medskip
	Given a directed graph $E$ with no multiple edges we define its \emph{adjacency matrix} $M$ to be the square matrix of dimension $|E^0|$, where 
	$$ M_{ij} = \begin{cases}
		1 & \mbox{if there exists an oriented edge from $i$ to $j$}, \\
		0 & \mbox{otherwise. }
	\end{cases}
	$$

	Reciprocally, a $\{0,1\}$-valued square matrix $M$ will give rise to a unique directed graph, which we will denote ${\rm Gr}(M)$, in the following way: We take the index set $I$ as the set of vertices and we join a pair of vertices $(i,j)\in I^2$ with an oriented edge from $i$ to $j$ precisely when $M(i,j)=1$. Obviously, $M$ is the adjacency matrix of $Gr(M)$.

	\subsection{Graph algebras, Exel-Laca algebras and full corners} 
	Let $E=(E^0,E^1,r,s)$ be a (possibly infinite, but countable) directed graph with the vertices $E^0$, the edges $E^1$ and the range and the source maps $r,s:E^1\to E^0$.
	
	We start with the definition of the (Cuntz-Krieger) graph C$^*$-algebras in the version adopted to arbitrary graphs. Note that earlier versions, given for finite (\cite{CK1980})
and row-finite (\cite{BPRS2000}) graphs, did not have (CK2).
	\begin{defi}(\cite[Definition 1]{FLR2000}) \label{defi_ck}
		The (Cuntz-Krieger) graph C$^*$-graph algebra of $E$, denoted by $C^*(E)$, is the universal C$^*$-algebra generated by a family of mutually orthogonal projections $\{p_v\colon v\in E^0\}$ and partial isometries $\{s_e\colon e\in E^1\}$ with mutually orthogonal ranges and satisfying the following relations:
		\begin{enumerate}
			\item[{\rm (CK1)}] $s_e^*s_e = p_{r(e)}$,
			\item[{\rm (CK2)}] $s_es_e^* \leq p_{s(e)}$,
			\item[{\rm (CK3)}] $p_v=\sum_{e: s(e)=v} s_es_e^*$ for $0<|s^{-1}(v)|<\infty$.
		\end{enumerate}
	\end{defi}
	For the existence and the uniqueness of $C^*(E)$ see \cite{FLR2000}.

Another generalization of Cuntz-Krieger algebras to infinite graphs was due to Exel and Laca. 
\begin{defi}\cite[Definition 7.1]{exellaca} 
	\label{def_exel_laca}
	Let $I$ be an arbitrary set and let $M=(m(i,j))_{i,j\in I}$ be a 0-1 matrix with no identically zero rows. We denote by $\O_M$, and call it the \emph{Exel-Laca algebra associated to $M$}, the universal C$^*$-algebra generated by a family of partial isometries $\{s_i\}_{i\in I}$, with the initial projections $q_i:=s_i^*s_i$ and the final (or range) projections $p_i:=s_is_i^*$, satisfying (EL1)-(EL4), where any $i,j\in I$:
	\begin{enumerate}
		\item[{\rm (EL1)}] $q_iq_j=q_jq_i$ ,
		\item[{\rm (EL2)}] $p_i$ and $p_j$ are orthogonal for $i\neq j$,
		\item[{\rm (EL3)}] $q_ip_j=m(i,j)p_j$
		\item[{\rm (EL4)}] for each pair of finite subsets $X,Y$ of $I$ such that the set 
		\begin{equation}\label{eq_el4_setJ}
			J_{X,Y}:=\{j\in \mathcal I\colon \prod_{x\in X} m(x,j)\prod_{y\in Y} [1-m(y,j)]=1\}\end{equation}
		is finite the following relation holds
		\begin{equation}\label{eq_el4_product}
			\prod_{x\in X} s_x^*s_x \prod_{y\in Y} (1-s_y^*s_y) = \sum_{j\in J_{X,Y}} s_js_j^*.
		\end{equation}
	\end{enumerate}
\end{defi}
\begin{defi}\cite[Sections 3,4]{exellaca} \label{defi_toeplitz}
 The universal unital C$^*$-algebra generated by a family of partial isometries $\{s_i\}_{i\in I}$ satisfying (EL1)-(EL3) with $q_i:=s_i^*s_i$ and $p_i:=s_is_i^*$ is called \emph{the Toeplitz-Exel-Laca algebra associated to $M$}, and denoted $\mathcal{T}\O_M$.
\end{defi}

Note that it follows from (EL2) that $s_i^*s_j=0$ for $i\neq j$ (Indeed, 
$s_i^*s_j = s_i^*s_is_i^*s_js_j^*s_j = s_i^*(p_ip_j)s_j =0$.) The condition (EL3) reads as $ p_j \perp q_i$ if $m(i,j)=0$ and $p_j\leq q_i$ if $m(i,j)=1$.

The fourth condition requires some interpretation. First we allow one of the set $X$ or $Y$ to be empty, but adopt the convention that the products in \eqref{eq_el4_setJ} or \eqref{eq_el4_product} over empty sets disappear (or equal 1). Next, in case $J_{X,Y}=\emptyset$, we understand that the sum over empty set on the right hand-side of \eqref{eq_el4_product} is zero. Last but not least, see \cite[after Theorem 8.6]{exellaca}, if there exists a finite set $Y$ such that $J_{\emptyset,Y}$ is finite, then (EL4) implies that $\O_M$ has a unit.

\medskip
The relation between graph C$^*$-algebras and Exel-Laca algebras has been studied for a long time, and results in two directions have been proved.
If $E$ is a locally finite graph with no sinks or sources, it was shown by Fowler, Laca and Raeburn \cite[Theorem 10]{FLR2000} that $C^*(E)$ is canonically isomorphic to the Exel-Laca algebra $\O_{M_E}$, where $M_E$ is the edge matrix for a graph $E$. By the latter we mean that $M_E$ is the matrix indexed by the edges of $E$ with $M(e,f)=1$ if $r(e)=s(f)$, and $M(e,f)=0$ otherwise. Note however (see \cite[beginning of Section 2]{Tomforde2003}) that not all matrices arise as the edge matrix of a graph. 

On the other hand, if $M$ is row-finite with no zero rows, then $Gr(M)$ is row-finite as a graph and $\O_M \simeq C^*(Gr(M))$ (see \cite[Lemma 2.4(2)]{KST2009}). 
In the non-row-finite case, this identification can fail: there exist non-row-finite matrices \(M\) for which \(C^*(\operatorname{Gr}(M))\) is not isomorphic to \(\mathcal O_M\) (\cite[Remark 4.4]{RS03}). Still, one can show that $C^*(Gr(M))$ is a C$^*$-subalgebra of $\O_M$ (\cite[Proposition 5.1]{RS03}). 

A stronger result linking Exel-Laca algebras to graph algebras has been proved by Katsura, Muhly, Sims and Tomforde.
\begin{thm}[\cite{kmst}, Proposition 5.2]
		\label{thm_kmst}
		For each matrix $M$ with no zero rows there exists a directed graph $E$ such that $\O_M$, the Exel-Laca algebra associated to $M$, is $*$-isomorphic to a full corner of the graph algebra $C^*(E)$. 
	\end{thm}
	Let us recall that if $A$ is a C$^*$-algebra and $p$ is a projection in the multiplier algebra $M(A)$, then the set $pAp=\{pap\colon a\in A\}$ is a C$^*$-subalgebra of $A$, called a \emph{corner} of $A$. The corner is \emph{full} if it is not contained in any proper ideal of $A$ (equivalently, if $ApA$ spans a dense subspace of $A$). Full corners of $A$ inherits many important properties from the algebra $A$ (see \cite[p.19]{raeburn}). 
	
	The proof of Theorm \ref{thm_kmst} passes through ultragraph algebras, but provides a constructive way of getting the graph $E$. However, in specific cases the construction becomes very complicated. That is why in our consideration we rather construct the graphs by hand.

\subsection{Posets}
We shortly recall here some notions from the order theory \cite[Section 3]{stanley} which we will use later: let $\I$ be a partially ordered set (poset). A poset $\I$ is called \emph{locally finite} if for any $x,y\in \I$ the interval $[x,y]:=\{z\in \I \colon x\preceq z \preceq y\}$ is finite. A \emph{chain} is a subset of $\I$ in which any two elements are comparable. 

For $S\subset \I$, an \emph{upper bound} of $S\in \I$ an element $z\in \I$ which is greater than or equal to any other element of $S$ (that is, satisfying $z\succeq s$ for all $s\in S$). A \emph{supremum} (often also called \emph{least upper bound} or \emph{LUB}) of $S$ is an upper bound $z$ of $S$ such that every upper bound $w$ of $S$ satisfies $w \succeq z$. 
If exists, the supremum is unique and must be comparable to all elements in $S$, but does not need to belong to $S$. If $x,y\in \I$, we denote by $x\vee y$ the \emph{join} of $x$ and $y$, that is the supremum of $\{x,y\}$, {if it exists}. Dually, a \emph{lower bound} of $S\in \I$ an element $z\in \I$ which is smaller than or equal to any other element of $S$ (that is, satisfying $z\preceq s$ for all $s\in S$). A \emph{infimum} (or \emph{greatest lower bound}) of $S$ is an element of $\I$ which is a lower bound $z$ such that every lower bound $w$ of $S$ satisfies $w \preceq z$. The \emph{meet} of $x,y\in \I$, $x \wedge y$, if it exists, is the infimum of $\{x,y\}$.

We also use the notation $x \sim y$ to mean that $x$ and $y$ are comparable: $x \preceq y$ or $y \preceq x$. Then we use $x \not\sim y$ to mean that $x$ and $y$ are not comparable. We note that noncomparable elements might have a common upper or lower bound. {An element $s\in \I$ is \emph{a maximal element in $S\subset \I$} if $s\in S$ and it is bigger or equal than everything it can be compared to; that is, for any $x\in S$ if $x\sim s$ then $x\preceq s$. A poset can have many maximal elements.}

\subsection{Trees}
A graph $E$ is called \emph{undirected} if the set of edges $E^1$ is a symmetric subset of $E^0\times E^0$, or equivalently if edges are formed by unordered pairs of vertices (the maps $s$ and $r$ play no role then). An undirected graph is called \emph{locally finite} if for every vertex, the number of edges that are incident to this vertex is finite.
A \emph{tree} $T$ is an undirected graph in which any two vertices are connected by exactly one path (alternatively, $E$ is connected and has no cycle). To denote a tree we use the standard undirected-graph notation $T=(V,E)$, where $V$ is the set of vertices and $E$ is  the set of edges. A tree $T$ is called \emph{rooted} if one of its vertex (the \emph{root}) is singled out. We say that a tree is \emph{countably infinite} if $|V|=\aleph_0$, that is, the cardinality of the set of vertices is $\aleph_0$. 
	
The edges $e\in E$ of a rooted tree can be assigned one of two natural orientations (in- and out-), and for the purpose of this paper we fix the \emph{out-orientation} to be the natural one. So $(v,w)$ is an edge of the directed rooted tree if $\{v,w\}$ is the edge of the undirected tree and if the unique path joining $w$ to the root passes through $v$ ($v$ is "closer" to the root than $w$). The orientation on a rooted trees yields a natural partial order structure: $v\preceq w$ if and only if there is an oriented path going from $v$ to $w$. If $v \preceq w$, let the unique directed path from $v$ to $w$ pass through the vertices $(v,i_2,\ldots, i_{n-1},w)$. We will write $[v,w] := {\{ v,i_2,\ldots, i_{n-1},w \}}$. The obvious variations of this notation are clear (e.g. $[v,w) = {\{v,i_2,\ldots, i_{n-1} \}}$).
	
A \emph{child of a vertex $v$} in a directed rooted tree is a vertex $w$ that is one graph edge further away from the root. More precisely, $w$ is a child of $v$ if the unique path joining $w$ to the root passes through $v$ and $(v,w)$ is an edge. If $w$ is a child of $v$, we say that $v$ is a \emph{parent} of $w$ and use the notation $p(w)=v$. Note that for any $w$ except the root the parent exists and is unique. For a given vertex $v$ we denote by $\CH_v$ the set of all children of $v$, and by $d_v=|\CH_v|$ the number of children of $v$. A \emph{leaf} is a vertex $v$ in a tree that has no child.
	
By the definition of the tree, the number of edges that are incident to a given vertex (in the undirected tree) equals the number of children (in the directed tree) plus 1. This implies that locally finite (undirected) trees are row-finite as directed graphs, and row-finite (directed) trees are locally finite as undirected graphs. 
	

\section{The algebra of Boolean-antimonotone creators}
\label{sec_fbam}

Let $(\I, \preceq)$ be a partially ordered set. Let us consider a family of one-dimensional Hilbert spaces $\{\mathcal{H}_{i}: \ i\in {\I}\}$, indexed by the set $\I$. For each $i\in {\I}$, we choose a basic vector $e_{i}\in \mathcal{H}_{i}$ of norm 1. 

For every $n\in {\N}$, we define the set of (comparable and) nondecreasing sequences of indices in $\I$ of length $n$, that is
$$\inc{n}:=\{{\bf i}=(i_{1}, \ldots, i_{n})\in \I^n: \quad i_{1}\preceq i_{2}\preceq \cdots \preceq i_{n}\}, \qquad \inc{\I} := \bigcup_{n=1}^\infty \inc{n}.$$
The \emph{discrete Boolean-antimonotone Fock space}, $\F$, is the Hilbert space spanned by the \emph{vacuum vector} $\Omega$ and the simple tensors of the form $f_{i_{1}}\otimes \cdots \otimes f_{i_{n}}$, where $f_{i_k}\in \mathcal{H}_{i_k}$ for $1 \le k \le n$, and $(i_{1}, \ldots, i_{n})\in \inc{n}$, endowed with the scalar product is given by 
$$\langle h_{i},\Omega \rangle=0,  \quad \text{ and } \quad \langle h_{i}, h_{j}\rangle=0  \quad \text{ if } i\neq j $$
and
$$\langle h_{i_{1}}\otimes\cdots\otimes h_{i_{n}}, f_{j_{1}}\otimes\cdots\otimes f_{j_{m}}\rangle=\delta_{mn}\prod_{k=1}^{n}\langle h_{i_{k}}, f_{h_{k}}\rangle
\quad \text{ if } \  {\bf i} \in \inc{n}, {\bf j}\in \inc{m}.
$$
where $\langle h_{i_{k}}, f_{j_{k}}\rangle$ is the scalar product in $\mathcal{H}_{i_{k}}$. 
Thus
$$\F = \C\Omega \oplus \bigoplus_{n=1}^\infty \bigoplus_{\bar{i}\in \inc{n}} \mathcal{H}_{i_1} \otimes \ldots \otimes \mathcal{H}_{i_n}.$$

Now, for any $i\in \I$ we  define the creation operator $A_{i}^{\dg}$ and the anihilation operator $A_{i}$ (by $e_i$) on $\F$ by the formulas 
\begin{align}
	A_{i}^{\dg} h & = \begin{cases}
		e_i & \text{ if } h=\Omega \\
		e_{i }\otimes h_{i_{1}}\otimes \cdots \otimes h_{i_{n}}& \text{ if } h=h_{i_{1}}\otimes \cdots \otimes h_{i_{n}}, i\preceq i_{1} \\
		0  & \text{ otherwise }
	\end{cases}
	\\
	A_{i} h & = \begin{cases}
		\langle e_{i }, h_{i_{1}}\rangle h_{i_2} \otimes \cdots \otimes h_{i_{n}}& \text{ if } h=h_{i_{1}}\otimes \cdots \otimes h_{i_{n}}, n\geq 1, i=i_{1} \\
		0  & \text{ otherwise }
	\end{cases}
\end{align}
Let us note that if we took noninreasing sequences of indices to index the basis of the Fock space (or if the order on the set $\I$ was reversed), our construction would give the bm-Fock space as defined in \cite{Wys2007,Wys2010}. The latter provides a model for the bm-independence. The bam-Fock space would rather provide a model for "Boolean-antimonotone independence". 
When $\I=\N$ we get the antimonotone Fock space considered in \cite[Section 3.2]{cdrw}. 

It is immediate to see that for any $i\in \I$, $(A_{i}^{\dg})^*=A_{i}$ and that $A_{i}^{\dg}$ and $A_{i}$ are bounded operators on $\F$. The crucial object in our paper will be the C$^*$-subalgebra of $B(\F)$ generated by all creators $\{A_{i}^\dg\}_{i\in \I}$ and/or anihilators $\{A_{i}\}_{i\in \I}$:
\begin{equation} \label{eq_ba-algebra}
	\A(\I):= C^*(\{A_{i}^{\dg}\colon i\in \I\}).
\end{equation}
We will also refer to it as \emph{the algebra of bam-creators}. 

\medskip
Let us denote by $P_i$ the projection onto the subspace of $\F$ spanned by simple tensors that start in $\mathcal{H}_i$, and let $Q_{i}$ denote the projection onto the subspace $\mathbb{C}\Omega \oplus \bigoplus_{j \succeq i} P_j \F$ of $\F$.  
	
It is immediate to check that, for any $i\in \I$, $A_i^\dg$ is a partial isometry with the range projection $P_i$ and the source projection $Q_i$, that is
	\begin{align} \label{lem-PQ-relations}
		P_i  & = A_{i}^{\dg}A_{i}, \qquad 
		Q_i = A_i A_i^\dg.
	\end{align}

%
	
\begin{rem}\label{rem_infimum}
If the set $\I$ has the infimum $\varepsilon$, then $\A(\I)$ is unital, as $A_{\varepsilon}A_{\varepsilon}^\dg = Q_\varepsilon=I_{\F}$. 
\end{rem}	

For a partially ordered set  $(\I, \preceq)$ we define the matrix $M(\I)=(m(i,j))_{i,j\in \I}$ by 
\begin{equation}\label{eq_matrix_m}
	m(i,j)=\begin{cases} 1 & \mbox{ if } i \preceq j \\ 0 & \mbox{ otherwise}. \end{cases}
\end{equation}
Note that $M(\I)$ has no zero row, since $m(i,i)=1$ for each $i\in \I$. 

\medskip

We are going to reveal the relation between $\A(\I)$, the algebra of bam-creators on $(\I, \preceq)$, and the Exel-Laca algebra $\O_{M(\I)}$. 

\begin{lemma}\label{lem_bam_el1-3}
	The family $\{A_i^\dg\colon i\in \I\}$ satisfies the condition (EL1)-(EL3) with the matrix $M(\I)$ given by \eqref{eq_matrix_m}.
\end{lemma}
	
\begin{proof} To prove (EL1) take $i,j\in I$, $i\neq j$. Then 
		\begin{align*}
			Q_iQ_j\Omega &= \Omega = Q_jQ_i\Omega, \\
			Q_iQ_j (h_{i_{1}}\otimes \cdots \otimes h_{i_{n}}) 
			& = \begin{cases}
				Q_i (h_{i_{1}}\otimes \cdots \otimes h_{i_{n}}) & \mbox{ if } j \preceq i_1 \\
				0 & \mbox{ if } j \not\preceq i_1
			\end{cases} \\
			& = \begin{cases}
				h_{i_{1}}\otimes \cdots \otimes h_{i_{n}} & \mbox{ if } j \preceq i_1 \mbox{ and } i \preceq i_1
				\\
				0 & \mbox{ if } j \not \preceq i_1 \mbox{ or } i \not \preceq i_1 
			\end{cases} \\
			& =Q_jQ_i (h_{i_{1}}\otimes \cdots \otimes h_{i_{n}}),
		\end{align*}
		so (EL1) holds. 

To prove (EL2) observe first that $P_i\Omega=0$ for all $i\in\I$ which implies $P_iP_j\Omega=0$. When $h=h_{i_1}\otimes \dots \otimes h_{i_n}$ as above, then $P_ih=h$ iff $i=i_1$, but then $P_jP_ih=P_jh=0$ since $j\neq i_1$. Otherwise $P_ih=0$ for $i\neq i_1$ in which case $P_jP_ih=0$. This shows (EL2). 

For proving (EL3) we first observe that $Q_iP_j\Omega=0=P_j\Omega$ for any $i,j\in \I$ (independently of $m(i,j)$). Now taking $h=h_{i_1}\otimes \dots \otimes h_{i_n}$ as above  with $i_1=j$ we have $Q_ih=h$ for $i\preceq j$ and $Q_ih=0$ otherwise, which agrees with $m(i,j)P_jh$. 

On the other hand, if $i_1\neq j$ then $P_jh=0$ independently of $i\in \I$. Hence (EL3) also holds. 
\end{proof}
    
We conclude (by the universal property of $\mathcal T\O_M$) that for an arbitrary, partially ordered set $\I$, the algebra $\A(\I)$ is always a quotient of the Toeplitz-Exel-Laca algebra, see Definition \ref{def_exel_laca} . The observation below shows that indeed, additional relations can be present in $\A(\I)$.  

\begin{rem} 
Let $P_\Omega$ denote the orthogonal projection onto $\C\Omega$ in $\F$. One can show by direct calculations that in $\A(\I)$ the following relations hold: 
\begin{align}
\label{rem_qi_qj}
Q_iQ_j &= Q_{i \vee j } \quad  \mbox{if the join $i \vee j$ exists,} \\
\label{rem_qi_pj}
Q_i &=P_\Omega+ \sum_{j\succeq i} P_j \quad \mbox{if } \{j\in \I \colon j\succeq i\} \ \ \mbox{is finite}.
\end{align}
\end{rem}

The vacuum projection $P_\Omega$ in the formulae above appears only conditionally. It may happen that the set $\{j\in \I \colon j\succeq i\}$ is never finite, and it may happen that $P_\Omega \not \in \A(\I)$. 

\begin{rem}
	Assume that $\I=\N$. Repeating the proof from \cite[Proposition 2.5]{cdrw} with the opposite ordering, one gets that $P_\Omega\not\in \A(\I)$.
\end{rem}
	
Below we present some simple sufficient conditions for the vacuum projection to belong to the algebra of bam-creators. 

\begin{lemma} \label{lem_p_omega}
	If $\I$ has a maximal element, or if $\I$ is an (out-oriented) {rooted} tree that is not linearly ordered, then 
	$P_\Omega\in \A(\I)$.
\end{lemma}

\begin{proof}
	If $\I$ has a maximal element $i\in \I$, then $\{ j : i \preceq j \}=\{i\}$, so $P_\Omega=Q_i-P_i\in \A(\I)$. 
	If $\I$ is an (out-oriented) rooted tree that is not linearly ordered, then it has at least two noncomparable elements, say $i\not\sim k$. Note that two elements of a rooted out-directed tree are noncomparable if and only if they have no common upper bound. Consequently, $\{ j : i \preceq j \text{ and } k \preceq j \}=\emptyset$, and $P_\Omega = Q_iQ_k\in \A(\I)$. 
\end{proof}	

\section{The algebra of bam-creators vs. Exel-Laca algebras}
\label{sec_exel-laca}
	
In this Section we study the condition (EL4) of the Exel-Laca algebras in the case when the matrix $M(\I)$ is induced by the partial order on $\I$, see \eqref{eq_matrix_m}. We will use capital letters $P_i$ and $Q_i$ to denote the range, resp.\ source projections on the Fock space, see \eqref{lem-PQ-relations}, and reserve the lowercase letters, $\{p_i\}_{i\in \I}$, $\{q_i\}_{i\in \I}$ for the range, resp.\ source projections in the Exel-Laca algebra associated to $M(\I)$. 
	
	To start with, observe that \eqref{eq_el4_setJ} can be specified as
	\begin{align*}
		J_{X,Y} &=\{j\in \I\colon \prod_{x\in X} m(x,j)\prod_{y\in Y} [1-m(y,j)]=1\}
		\\ & 
		= \{j\in \I\colon \forall_{x\in X} \ m(x,j)=1 \wedge \forall_{y\in Y} \ m(y,j)=0\} 
		\\ &
		=\{j\in \I\colon \forall_{x\in X} \ (x\preceq j)  \wedge \forall_{y\in Y}\  (j \prec y \text{ or } y \not\sim j)\}
	\end{align*}
	and the condition (EL4) can be rewritten as follows. For any $X,Y\subset \I$ finite the following implication holds:
	\begin{equation}\label{eq_el4_product_ba}
		\tag{EL4}
		 |J_{X,Y}|<\infty \ \Rightarrow \quad	\prod_{x\in X} q_x \prod_{y\in Y} (1-q_y) = \sum_{j\in J_{X,Y}} p_j.
	\end{equation}
We aim at checking when the  bam-creators satisfy (EL4). For this purpose it will be useful to list all the cases of (EL4) to be taken care of (see conventions below Definition \ref{def_exel_laca}).  The following notation for nonempty finite subsets $X,Y$ of $\I$ is self explanatory.  
	\begin{enumerate}
		\item[(EL4$_{\emptyset,\emptyset}$)] 		
		In this case $J_{\emptyset,\emptyset} = \I$ is finite if and only if $\I$ is finite. In such case the left hand-side of the equation in (EL4) equals $1$ (hence, the algebra would have the unit) whereas the right hand-side equals the sum $\sum_{j\in \I} p_j$. Consequently, (EL4$_{\emptyset,\emptyset}$) reads as: if $\I$ is finite, then $\sum_{j\in \I} p_j=1$. If $\I$ is infinite, (EL4$_{\emptyset,\emptyset}$) is vacuously satisfied.
		
		\item[(EL4$_{X,\emptyset}$)] 		
We note that $J_{X,\emptyset} = \{j\in \I\colon \forall_{x\in X} \ (x\preceq j)\}$ is the set of upper bounds of the set $X$. The condition (EL4$_{X,\emptyset}$) is thus equivalent to
		$$
		\prod_{x\in X} q_x = \sum_{j \in J_{X,\emptyset}} p_j
		$$
if $|J_{X,\emptyset}|<\infty$, and is vacuously true if $|J_{X,\emptyset}| = \infty$.
				
		\item[(EL4$_{\emptyset, Y}$)]
		If 
		$J_{\emptyset,Y}=\{j\in \I\colon \forall_{y\in Y}\  (j \prec y \text{ or } y \not\sim j)\}$
		is finite, then $\prod_{y\in Y} (1-q_y) = \sum_{j\in J_{X,Y}} p_j$. Note that if we can find a nonempty $Y$ for which $J_{\emptyset,Y}$ is finite, then the algebra contains the unit. 
		
		\item[(EL4$_{X, Y}$)] For $X,Y$ nonempty we just have (for $J_{X,Y}$ finite)
		$$\prod_{x\in X} q_x \prod_{y\in Y} (1-q_y) = \begin{cases}
		0, & \mbox{if } J_{X,Y}= \emptyset, \\
		\sum_{j \in J_{X,Y}} p_j & \mbox{otherwise.}
		\end{cases}$$
	\end{enumerate}
	
The following observation reveals that the bam-creators on an arbitrary poset $\I$ need not satisfy (EL4). 
\begin{ex}\label{ex_noEL4}
If $J_{X,\emptyset}$ is finite, then the lefthand side of $(EL4_{X,\emptyset})$ is $\prod_{x \in X} Q_x \ge P_\Omega$, while the righthand side is orthogonal to $P_\Omega$. This would apply for any finite poset $\I$ and any nonempty subset $X \subseteq \I$. 
\end{ex}

Due to a great variety of posets, it is difficult to say more about (EL4) in general. That is why, starting from now, we restrict our attention to the following special case. 
    
\begin{assump} \label{assump}
    Consider a tree $T=(V,E)$ and assume it is countably-infinite, locally finite (as a graph) and rooted. Then $\I=V$ is a poset with the order given by the out-orientation on $T$. Note that $V$ is always locally finite as a poset and that the root is the infimum of $\I$. 
\end{assump}

\begin{defi} \label{defi el4}
In the case of the operators $P_i,Q_i \in B(\F)$ we will use the notation (EL4$'$) for the following variation of (EL4): for $J_{X,Y}$ finite,
\begin{equation}
\prod_{x \in X} Q_x \prod_{y \in Y} (1 - Q_y) = P_\Omega + \sum_{j \in J_{X,Y}} P_j. \tag{EL4$'$}
\end{equation}
\end{defi}

	\begin{lemma}\label{lem_bam_el4_almost}
	Let $\I$ be as in Assumption \ref{assump}. 
	\begin{enumerate}
		\item[(a)] If $\I$ is linearly ordered and has no leaves, then the family $\{A_i^\dg\colon i\in \I\}$ satisfies the condition (EL4).
		\item[(b)] If the hypothesis of (a) does not hold, then:
\begin{itemize}
\item $(EL4)$ holds if $Y \not= \emptyset$, or if $X=Y=\emptyset$ and $\I$ is infinite;
\item $(EL4')$ holds if $Y = \emptyset$ and $X\neq \emptyset$, or if $X=Y=\emptyset$ and $\I$ is finite.
\end{itemize}
	\end{enumerate}
	\end{lemma}

	\begin{proof}
In the proof, $X,Y\subset \I$ denote nonempty finite sets. 

{\bf Ad (a).} If $\I$ is a countably infinite, linearly ordered, leafless rooted tree, then it is isomorphic to $\N$ and so $J_{\emptyset,\emptyset}=\I$ is not finite. This shows that (EL4$_{\emptyset,\emptyset}$) is trivially satisfied. If $X \not= \emptyset$ is finite, then it always has the maximal element $x_{\max}$, but $J_{X,\emptyset}=\{j\in \N\colon j \geq x_{\max}\}$ will never be finite, hence (E4L$_{X,\emptyset}$) is also trivially satisfied. On the other hand, for $Y\neq \emptyset$ finite, there will always exist $y_{\min}\in Y$, the minimal element in $Y$, and 
$J_{\emptyset,Y}=\{1,2,\ldots, y_{\min}-1\}$ will always be finite. It follows from \eqref{rem_qi_qj} that $(1-Q_i)(1-Q_j) = 1-Q_{\min(i,j)}$, so the left-hand side of (EL4$_{\emptyset,Y}$) reduces to $\prod_{y\in Y} (1-Q_y) = 1-Q_{ y_{\min}}$. This is a projection onto the span of all simple tensors that start in $H_k$, where $k<y_{\min}$. This is exactly $\sum_{j\in J_{X,Y}} P_j$. 

We are left to check (EL4$_{X,Y}$) for $X,Y$ finite. If $J_{X,Y}\neq \emptyset$ and finite, then $J_{X,Y}$ must be of the form $\{x_{\max},\ldots, y_{\min}-1\}$ with $x_{\max}<y_{\min}$. Then we see (by the same reasoning as in the previous case) that the part
$\prod_{x\in X} Q_x = Q_{x_{\max}}$
preserves $\Omega$ and simple tensors that start at $H_j$ with $j \geq x_{\max}$,
whereas the part
$\prod_{y\in Y} (1-Q_y)=1-Q_{ y_{\min}} $
kills $\Omega$ and those simple tensors that start at $H_j$ with $j \geq y_{\min}$. 
What survive are the simple tensors that start exactly at $H_j$ with $j\in J_{X,Y}$. Each such vector will be preserved by exactly one of the projections $P_j$ ($j\in J_{X,Y}$), so
$$ \prod_{x\in X} Q_x \prod_{y\in Y} (1-Q_y) = \sum_{j\in J_{X,Y}} P_j$$
holds.

Lastly, if $J_{X,Y}=\emptyset$, we must have a pair $(x,y)\in X\times Y$ such that $x\geq y$. Then $Q_x(1-Q_y)=0$, and hence also $\prod_{x\in X} Q_x \prod_{y\in Y} (1-Q_y) = 0$.


\medskip
{\bf Ad (b).} If $\I$ is finite, $\sum_{j\in \I} P_j$ is the projection onto $P_\Omega^\perp$, so $\sum_{j\in \I} P_j=I-P_\Omega$ and (EL4$_{\emptyset,\emptyset}'$) holds. If $\I$ is infinite then (EL4$_{\emptyset,\emptyset}$) holds vacuously, as $J_{\emptyset,\emptyset}$ is infinite.

Next recall that because $\I$ is a rooted out-directed tree, two elements of $\I$ are noncomparable if and only if they have no common upper bound. It follows that $J_{X,Y} = \emptyset$ if $X$ is not linearly ordered. In the case that $X$ is linearly ordered {(and finite)}, it contains a maximal element that we denote by $x_{\max}$.

We next check (EL4$'_{X,\emptyset}$). Then
		$$J_{X,\emptyset} = \{j\in \I\colon \forall_{x\in X} \ (x\preceq j)\}=
		\begin{cases}
			\{j\in \I\colon j \succeq x_{\max}\} & \mbox{if } X \mbox{ is linear},\\
			\emptyset & \mbox{otherwise.}
		\end{cases}
		$$
Thus if $J_{X,\emptyset}$ is nonempty, then $J_{X,\emptyset}$ is finite only if all the branches leaving $x_{\max}$ are finite, so in particular $\I$ must have leaves. Then $J_{X,\emptyset} = \{ j : x_{\max} \preceq j \}$, and by \eqref{rem_qi_pj}, 
$$ \prod_{x\in X} Q_x = Q_{x_{\max}} = P_\Omega + \sum_{j\in J_{X,\emptyset}} P_j,$$ verifying $(EL4'_{X,\emptyset})$. If the tree is leafless, the set $J_{X,\emptyset}$ will never be finite and  (EL4$'_{X,\emptyset}$) holds trivially.

If $J_{X,\emptyset}$ is empty, then $X$ must have at least two noncomparable elements. Then $ \prod_{x\in X} Q_x = P_\Omega$ again verifying $(EL4'_{X,\emptyset})$.

Now we suppose that $Y \not= \emptyset$. We note that the lefthand side of (EL4) has at least one factor of the form $1 - Q_y$, and hence is orthogonal to $P_\Omega$. Therefore we will verify (EL4). First we suppose that $J_{X,Y}$ is finite and nonempty. Then as we observed earlier, $X$ must be linear. If $X$ is nonempty we let $x_{\max}$ be its maximal element. If $X$ is empty we let $x_{\max}$ denote the root. Then $J_{X,Y} = \{ j \in \I : x_{\max} \preceq j \text{ and } y \not\preceq j \text{ for all } y \in Y \}$. Since $J_{X,Y}$ is finite, it must be the case that each infinite path starting at $x_{\max}$ passes through an element of $Y$ (since an infinite path starting at $x_{\max}$ and not meeting $Y$ is entirely contained in $J_{X,Y}$). Let $T_0$ be the subtree of $T$ consisting of those vertices $j \succeq x_{\max}$ such {that} the path from $x_{\max}$ to $j$ is disjoint from $Y$. Then $T_0$ does not contain an infinite path. Then $J_{X,Y} = T_0$. Now we see that $\prod_{x \in X} Q_x = Q_{\max}$ is the projection onto the span of $\Omega$ and all simple tensors beginning in $\mathcal{H}_j$ with $j \succeq x_{\max}$, whereas $\prod_{y \in Y} (1 - Q_y)$ kills precisely the span of $\Omega$ and all simple tensors beginning in $\mathcal{H}_j$ with $j \succeq y$ for some $y \in Y$. The product of these two is the projection onto the span of simple tensors that begin in $\mathcal{H}_j$ for $j \in J_{X,Y}$. Each such simple tensor is preserved by exactly one of the projections $P_j$ with $j \in J_{X,Y}$. This verifies (EL4).

Finally we consider the case that $J_{X,Y}$ is empty. If $X$ is not linear, then $X$ contains two elements $x,x'$ that are noncomparable. Then $Q_x Q_{x'} = P_\Omega$. Letting $z \in Y$, we have
\begin{equation*}
\prod_{x \in X} Q_x \prod_{y \in Y} (1 - Q_y) = Q_x Q_{x'} (1 - Q_z) \prod_{x \in X} Q_x \prod_{y \in Y} (1 - Q_y) = 0.
\end{equation*}
Hence (EL4) holds. Suppose that $X$ is linear. Since $J_{X,Y} = \emptyset$, for $j \in \I$ we have that if $x_{\max} \preceq j$ then $y \preceq j$ for some $y \in Y$. In particular there is $y_0 \in Y$ with $y_0 \preceq x_{\max}$. But then $Q_{x_{\max}} (1 - Q_{{y_0}}) = 0$, verifying (EL4).
\end{proof}
	
Let us observe that if $\I$ is linearily ordered and infinite (so $\I=\N$), Lemma \ref{lem_bam_el4_almost} shows that the bam-creators satisfy Exel-Laca relations. In the non-linearily ordered case, the remark above suggests that quotienting the algebra $\A(\I)$ by the ideal generated by $P_\Omega$ will give as the Exel-Laca algebra $\O_A$. Let us study this ideal more. 

\begin{lemma}
	Let $\I$ be as in Assumption \ref{assump} and assume, moreover, that $T$ is leafless and not linearily ordered. 
	Then: 
	\begin{enumerate}
		\item[(a)] $P_\Omega\in \A(\I)$. 
		\item[(b)] the closed two-sided $*$-ideal in $\A(\I)$ generated by $P_\Omega$, $\mathcal J_\Omega$, equals to $\mathcal K(\I)$, the compact operators in $B(\F)$. 
		\item[(c)] $\mathcal J_\Omega$ is an essential ideal, that is every other non-zero closed two-sided $*$-ideal in $\A(\I)$ has a non-zero intersection with $\mathcal J_\Omega$. 
	\end{enumerate}  
\end{lemma}
	
\begin{proof}
	If $\I$ has at least two branches, there exists at least two noncomparable elements in $\I$, say $i\not\sim k$. Then since $\I$ is a tree, there is no $j\in \I$ such that $i\preceq j$ and $k\preceq j$. Consequently, $P_\Omega=Q_iQ_k \in \A(\I)$.

	Now we prove (b). Recall the orthonormal basis for $\F$: $\{ e_{\bf i} = e_{i_1} \otimes \cdots \otimes e_{i_m} : {\bf i} = (i_1, \ldots, i_m) \in {\rm Inc}(\I) \}\cup \{e_{\boldsymbol{\emptyset}}\}$ (where $ e_{\boldsymbol{\emptyset}}:=\Omega$). We let $E_{{\bf i},{\bf j}}$ denote the corresponding matrix unit. Now let ${\bf i} = (i_1, \ldots, i_m),{\bf j} = (j_1, \ldots, j_n),{\bf k} = (k_1, \ldots, k_p) \in \mathtt{I}$. Then
	\begin{align*}
	A_{j_n} \cdots A_{j_1} e_{k_1} \otimes \cdots \otimes e_{k_p}
	&= \begin{cases}
	\Omega,& {\text{ if } n=p, \ {\bf k} = {\bf j} }\\
	e_{k_{n+1}} \otimes \cdots \otimes e_{k_p}, &\text{ if } {n<p}, \ k_\ell = j_\ell,\ 1 \le \ell \le n,  \\
	0, &\text{ else}
	\end{cases} \\
	P_\Omega A_{j_n} \cdots A_{j_1} e_{k_1} \otimes \cdots \otimes e_{k_p}
	&= \begin{cases}
	\Omega, &\text{ if } {\bf k} = {\bf j} \\
	0, &\text{ else}
	\end{cases} \\
	A_{i_1}^{\dg} \cdots A_{i_m}^{\dg} P_\Omega A_{j_n} \cdots A_{j_1} e_{k_1} \otimes \cdots \otimes e_{k_p}
	&= \begin{cases}
	e_{\bf i}, &\text{ if } {\bf k} = {\bf j} \\
	0, &\text{ else}.
	\end{cases}
	\end{align*}
	Therefore $E_{{\bf i},{\bf j}} = A_{i_1}^{\dg} \cdots A_{i_m}^{\dg} P_\Omega A_{j_n} \cdots A_{j_1} \in \mathcal J_\Omega$ for each matrix unit $E_{\bf i, j}$. This implies that the compacts $\mathcal K(\I) \subset \mathcal J_\Omega${,} and as $\mathcal K(\I)$ is an ideal, it must equal $\mathcal J_\Omega$.
		
	Lastly, since the compact operators form an essential ideal in the algebra of all bounded operators, $\mathcal J_\Omega$ is essential in $\mathcal A(\I)$.
	\end{proof}

Recall that an \emph{essential} extension of a C$^*$-algebra $B$ by the C$^*$-algebra \(\mathcal{K}\) of compact operators is defined by a short exact sequence:
$$0\rightarrow \mathcal{K}\rightarrow E\rightarrow B\rightarrow 0.$$
Here, $E$ is a C$^*$-algebra that contains \(\mathcal{K}\) as an essential closed two-sided ideal, {hence $\CK \subseteq E \subseteq B(H)$}, and the quotient $E/ \mathcal{K}$ is isomorphic to $B$. {If $B$ is unital, the extension is \textit{unital} if $1_H \in E$.}

\begin{thm} \label{thm_exel_laca}
	Let $\I$ be as in Assumption \ref{assump} and assume, moreover, that $T$ is leafless. Let $\O_M$ denotes the Excel-Laca algebra associated to the matrix $M=(m(i,j))_{i,j\in \I}$ with 
	$$m(i,j)=\begin{cases}
		1 & \mbox{ if }i \preceq j, \\
		0 & \mbox{ if }i \succ j \mbox{ or } i \not\sim j.
	\end{cases}$$
	
	Then the C$^*$-algebra $\A(\I)$, generated by all creators $\{A_i^+\}_{i \in \I}$ on the bam-Fock space $\F$, is $*$-isomorphic to:	
	\begin{enumerate}
		\item \label{thm_exel_laca_one} $\O_M$ if $\I$ is linearily ordered;
		\item \label{thm_exel_laca_two} an essential unital extension of $\O_M$ {by $\mathcal K(\mathtt{I})$} if $\I$ is not linearily ordered. 
	\end{enumerate}
\end{thm}
	
	\begin{proof}
		Let us assume $\I$ is not linearily ordered and let 
		Let $\mathcal{B}(\I):=\A(\I)/\mathcal J_\Omega$, where $\mathcal J_\Omega$ is the closed two-sided $*$-ideal generated by $P_\Omega$. By Lemma \ref{lem_p_omega}, $\mathcal J_\Omega=\mathcal K (\I)$. Let $\pi: \A(\I) \to \mathcal{B}(\I)$ be the quotient map. Lemmas \ref{lem_bam_el1-3} and \ref{lem_bam_el4_almost} show that the family $\{[A_i^\dg]\colon i\in \I\}$ satisfies the conditions (EL1)-(EL4) (where $[T] := T + \mathcal{K}(\mathtt{I}) \in B(\F) / \mathcal{K}(\mathtt{I})$). 
		
		Now the statement follows from the uniqueness theorem for Excel-Laca algebras. More precisely (see also \cite[Theorem 2.4]{cdrw}), using the universality of $\O_A$, the map 
		$$\rho: \O_A \ni s_i \mapsto [A_i^\dg] \in \mathcal B(\I)$$ 
		extends to a (surjective) $*$-homorphism ($*$-representation). Assume $\mathcal R :=\ker \rho$ is non-trivial. Then it is a two-sided ideal in $\O_A$. Since $\I$ is assumed to be leafless, the graph associated to the matrix $M$ has no terminal circuits, and by \cite[Corollary 13.1]{exellaca}, there exists a $s_{i}\in \mathcal R$. But then $[A_i^\dg] = \rho (s_i) =0$, which would mean that $A_i^+\in \mathcal K(\I)$. But $A_i^+$ is not compact. This shows that $\rho$ is faithfull, so a $*$-isomorphism. Consequently, $\A(\I)/\mathcal K(\I) \cong \O_M$ with $\mathcal K(\I)$ being an essential ideal and $\A(\I)$ being unital (see Remark \ref{rem_infimum}). Hence $\A(\I)$ is $*$-isomorphic to an essential unital extension of $\O_M$ by $\mathcal K(\I)$. 
		
		For the case $\I$ linearily ordered, repeat the argument above for $A_i^\dg$ instead of $[A_i^\dg]$. 
	\end{proof}
	
	\begin{rem}	
		\begin{enumerate}
			\item Note that the case $\I$ linearily ordered agrees with the result of \cite{cdrw}. 
			
			\item We will see in Remark \ref{rem_unique} that the essential unital extension of $\O_M$ {by $\mathcal K$} is unique. 

            \item In \cite[Section 4]{exellaca} the authors remarked that the Toeplitz-Exel-Laca algebras (Definition \ref{defi_toeplitz}) are strictly larger extensions of the usual extension of $\O_M$ by the compact operators, as happens in the case of finite irreducible matrices. Our result shows that that the algebra of bam-creators can be seen a concrete realization of the "small" analogue of the standard Toeplitz-Cuntz algebra $\mathcal{T}\O_n$.
			
		\end{enumerate}
	\end{rem}

	\section{Exel-Laca algebras of the rooted trees vs. graph algebras}
\label{sec_meagre_graph}
	
	We saw in Theorem \ref{thm_exel_laca} in the previous section that there is a close relation between the algebra of Boolean-antimonotone creators indexed by $\I$ and the Exel-Laca algebra associated to the adjacency matrix of a graph ${\rm Gr}(\I)$. All this held under the assumption that $\I$ is a countable, locally finite, leafless rooted tree with the natural order given by the out-orientation. We keep this assumption in this Section. 
    	
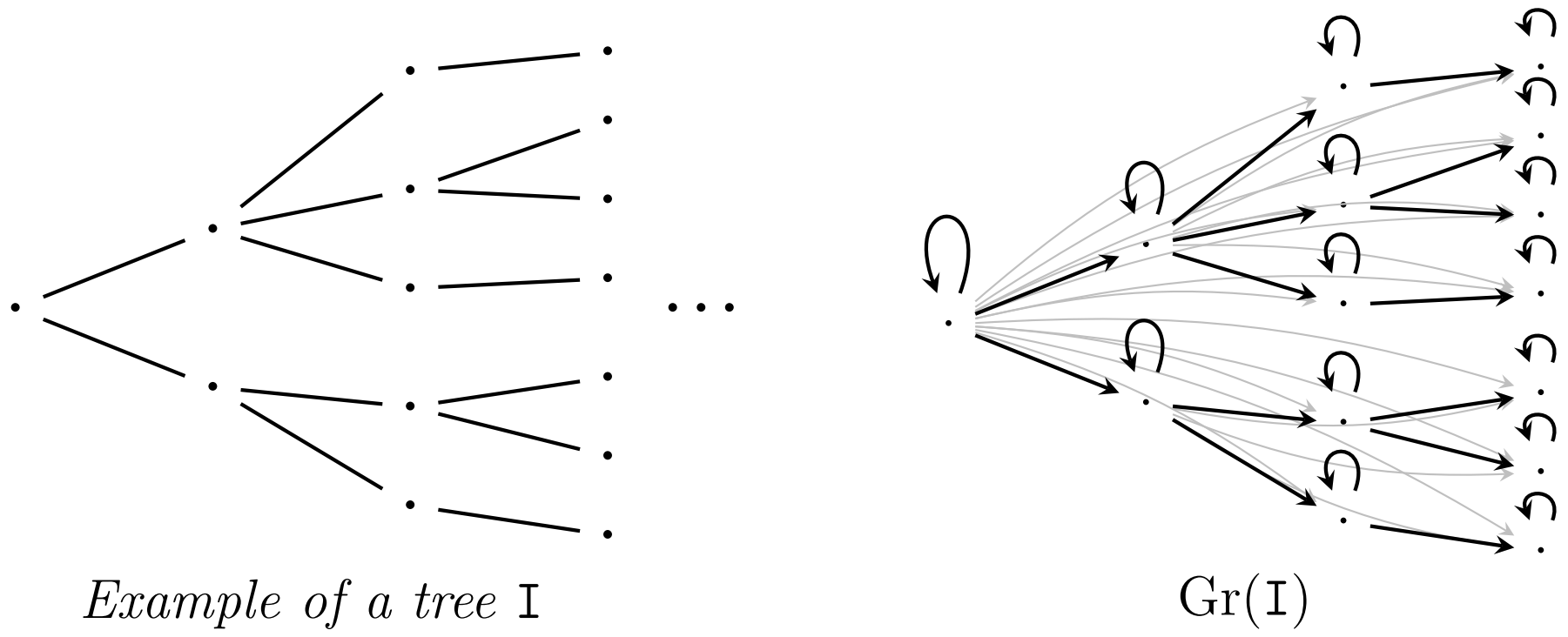
\begin{figure}[ht] 
		\centering
		\begin{tikzpicture}[scale=1.5] 
			\node (1) at (1,0) [rectangle] {$\bdot$};
			\node (21) at (2,0.4) [rectangle] {$\bdot$};
			\node (22) at (2,-0.4) [rectangle] {$\bdot$};
			\node (31) at (3,1.2) [rectangle] {$\bdot$};
			\node (32) at (3,0.6) [rectangle] {$\bdot$};
			\node (33) at (3,0.1) [rectangle] {$\bdot$};
			\node (34) at (3,-0.5) [rectangle] {$\bdot$};
			\node (35) at (3,-1) [rectangle] {$\bdot$};
			\node (41) at (4,1.3) [rectangle] {$\bdot$};
			\node (42) at (4,0.95) [rectangle] {$\bdot$};
			\node (43) at (4,0.55) [rectangle] {$\bdot$};
			\node (44) at (4,0.15) [rectangle] {$\bdot$};
			\node (45) at (4,-0.35) [rectangle] {$\bdot$};
			\node (46) at (4,-0.75) [rectangle] {$\bdot$};
			\node (47) at (4,-1.15) [rectangle] {$\bdot$};
			\node (5) at (4.5,0) [rectangle] {$\boldsymbol{\cdots}$};
			
			\draw[thick] (1) -- (21) node[pos=0.5,inner sep=0.5pt,above=1pt] {};
			\draw[thick] (1) -- (22) node[pos=0.5,inner sep=0.5pt,above=1pt] {};
			\draw[thick] (21) -- (31) node[pos=0.5,inner sep=0.5pt,above=1pt] 
			{};
			\draw[thick] (21) -- (32) node[pos=0.5,inner sep=0.5pt,above=1pt] {};
			\draw[thick] (21) -- (33) node[pos=0.5,inner sep=0.5pt,above=1pt] {};
			\draw[thick] (22) -- (34) node[pos=0.5,inner sep=0.5pt,above=1pt] {};
			\draw[thick] (22) -- (35) node[pos=0.5,inner sep=0.5pt,above=1pt] {};
			\draw[thick] (31) -- (41) node[pos=0.5,inner sep=0.5pt,above=1pt] {};
			\draw[thick] (32) -- (42) node[pos=0.5,inner sep=0.5pt,above=1pt] {};
			\draw[thick] (32) -- (43) node[pos=0.5,inner sep=0.5pt,above=1pt] {};
			\draw[thick] (33) -- (44) node[pos=0.5,inner sep=0.5pt,above=1pt] {};
			\draw[thick] (34) -- (45) node[pos=0.5,inner sep=0.5pt,above=1pt] {};
			\draw[thick] (34) -- (46) node[pos=0.5,inner sep=0.5pt,above=1pt] {};
			\draw[thick] (35) -- (47) node[pos=0.5,inner sep=0.5pt,above=1pt] {};
			\node at (2.5,-1.5) {\textit{Example of a tree $\I$}};
		\end{tikzpicture}
		\hspace{1cm}
		\begin{tikzpicture}[scale=1.5]
			\node (1) at (1,0) [rectangle] {$\cdot$}; 
			\node (21) at (2,0.4) [rectangle] {$\cdot$}; 
			\node (22) at (2,-0.4) [rectangle] {$\cdot$};
			\node (31) at (3,1.2) [rectangle] {$\cdot$}; 
			\node (32) at (3,0.6) [rectangle] {$\cdot$};
			\node (33) at (3,0.1) [rectangle] {$\cdot$};
			\node (34) at (3,-0.5) [rectangle] {$\cdot$};
			\node (35) at (3,-1) [rectangle] {$\cdot$};
			\node (41) at (4,1.3) [rectangle] {$\cdot$}; 
			\node (42) at (4,0.95) [rectangle] {$\cdot$};
			\node (43) at (4,0.55) [rectangle] {$\cdot$};
			\node (44) at (4,0.15) [rectangle] {$\cdot$};
			\node (45) at (4,-0.35) [rectangle] {$\cdot$};
			\node (46) at (4,-0.75) [rectangle] {$\cdot$};
			\node (47) at (4,-1.15) [rectangle] {$\cdot$};
			
			\begin{scope}[gray!50, ->, >=stealth, thin]
				\foreach \target in {31,32,33,34,35,41,42,43,44,45,46,47} 
				\draw (1) edge[bend left=10] (\target);
				
				\foreach \target in {41,42,43} \draw (21) edge[bend left=12] (\target);
				\draw (21) edge[bend left=8] (44);
				\foreach \target in {45,46,47} \draw (22) edge[bend right=12] (\target);
				
			\end{scope}
			
			\begin{scope}[thick, ->, >=stealth]
				\draw (1) -- (21); \draw (1) -- (22);
				\draw (21) -- (31); \draw (21) -- (32); \draw (21) -- (33);
				\draw (22) -- (34); \draw (22) -- (35);
				\draw (31) -- (41); \draw (32) -- (42); \draw (32) -- (43);
				\draw (33) -- (44); \draw (34) -- (45); \draw (34) -- (46);
				\draw (35) -- (47);
			\end{scope}
			
			\begin{scope}[thick, <-, >=stealth]
				\draw (1) edge [out=110, in=70, looseness=12] (1);
				\foreach \n in {21,22} \draw (\n) edge [out=110, in=70, looseness=8] (\n);
				\foreach \n in {31,32,33,34,35} \draw (\n) edge [out=110, in=70, looseness=6] (\n);
				\foreach \n in {41,42,43,44,45,46,47} \draw (\n) edge [out=110, in=70, looseness=4] (\n);
			\end{scope}
			\node at (2.5,-1.4) {${\rm Gr} (\I)$};
		\end{tikzpicture}
		\caption{The (non row-finite) graph associated to a countable, locally finite, leafless, rooted tree} 
		\label{fig:tree}
	\end{figure}

	Let $\I$ be the tree as mentioned above. The associated graph ${\rm Gr} (\I)$, see Section \ref{sec_graphs}, has $\I$ as the vertex set, and where the edges are pairs $(i,j)$ with $i\preceq j$. Note that ${\rm Gr} (\I)$ is the transitive closure of an \emph{out-oriented} tree $\I$, see Figure \ref{fig:tree}. Black arrows (except loops) show the parent-child relation, the grey arrows show ancestor-descendant relation. 

Our aim is to find a graph $E$ such that $\O_M$ is $*$-isomorphic to a full corner of the graph algebra $C^*(E)$. The existence of such a graph algebra is guaranteed by Theorem \ref{thm_kmst} and in our case the construction of a row-finite graph provided by Katsura, Muhly, Sims and Tomforde \cite[Section 3]{kmst} is relatively simple. However, we give below a graph $E$ that is yet a little bit simpler than the one obtained by following the their recipe. We will show directly that $\A(\I)$ is isomorphic to a full corner of $C^*(E)$.
	
	\medskip
	\begin{defi}
		\label{def_meagre-graph}
		Let $\I$ be as in Assumption \ref{assump} with $T$ leafless. We define the {\bf meagre graph} associated to $\I$, denoted by $E_\I$, to be $E_\I=(E_\I^0,E_\I^1,s_\I,r_\I)$
		$$E_\I^0=\{z_i\colon i\in \I\}, \quad E_\I^1 = \{\alpha_i, \beta_i\colon i\in \I\}$$
		and 
		$$s_\I(\alpha_i)=z_{p(i)}, \quad r_\I(\alpha_i) = z_i, \qquad s_\I(\beta_i)=r_\I(\beta_i) = z_i, \qquad i\in \I.$$
		Recall that $p(i)$ denotes the (unique) parent of $i$. If the set $\I$ is clear from the context, we will omit the subscript $\I$. An example of meagre graph can be found in Figure \ref{fig:graph-e}. 
	\end{defi}

	\begin{figure}[ht] 
		\centering
		\begin{tikzpicture}[scale=1.5] 
			\node (1) at (1,0) [rectangle] {$\bdot$};
			\node (21) at (2,0.4) [rectangle] {$\bdot$};
			\node (22) at (2,-0.4) [rectangle] {$\bdot$};
			\node (31) at (3,1.2) [rectangle] {$\bdot$};
			\node (32) at (3,0.6) [rectangle] {$\bdot$};
			\node (33) at (3,0.1) [rectangle] {$\bdot$};
			\node (34) at (3,-0.5) [rectangle] {$\bdot$};
			\node (35) at (3,-1) [rectangle] {$\bdot$};
			\node (41) at (4,1.3) [rectangle] {$\bdot$};
			\node (42) at (4,0.95) [rectangle] {$\bdot$};
			\node (43) at (4,0.55) [rectangle] {$\bdot$};
			\node (44) at (4,0.15) [rectangle] {$\bdot$};
			\node (45) at (4,-0.35) [rectangle] {$\bdot$};
			\node (46) at (4,-0.75) [rectangle] {$\bdot$};
			\node (47) at (4,-1.15) [rectangle] {$\bdot$};
			\node (5) at (4.5,0) [rectangle] {$\boldsymbol{\cdots}$};
			
			\draw[thick] (1) -- (21) node[pos=0.5,inner sep=0.5pt,above=1pt] {};
			\draw[thick] (1) -- (22) node[pos=0.5,inner sep=0.5pt,above=1pt] {};
			\draw[thick] (21) -- (31) node[pos=0.5,inner sep=0.5pt,above=1pt] 
			{};
			\draw[thick] (21) -- (32) node[pos=0.5,inner sep=0.5pt,above=1pt] {};
			\draw[thick] (21) -- (33) node[pos=0.5,inner sep=0.5pt,above=1pt] {};
			\draw[thick] (22) -- (34) node[pos=0.5,inner sep=0.5pt,above=1pt] {};
			\draw[thick] (22) -- (35) node[pos=0.5,inner sep=0.5pt,above=1pt] {};
			\draw[thick] (31) -- (41) node[pos=0.5,inner sep=0.5pt,above=1pt] {};
			\draw[thick] (32) -- (42) node[pos=0.5,inner sep=0.5pt,above=1pt] {};
			\draw[thick] (32) -- (43) node[pos=0.5,inner sep=0.5pt,above=1pt] {};
			\draw[thick] (33) -- (44) node[pos=0.5,inner sep=0.5pt,above=1pt] {};
			\draw[thick] (34) -- (45) node[pos=0.5,inner sep=0.5pt,above=1pt] {};
			\draw[thick] (34) -- (46) node[pos=0.5,inner sep=0.5pt,above=1pt] {};
			\draw[thick] (35) -- (47) node[pos=0.5,inner sep=0.5pt,above=1pt] {};
			\node at (2.5,-1.5) {\textit{Example of a tree $\I$}};
		\end{tikzpicture}
		\hspace{1cm}
		\begin{tikzpicture}[scale=1.8]
			\node (1) at (1,0) [rectangle] {$z_\epsilon$};
			\node (21) at (2,0.4) [rectangle] {$z_1$};
			\node (22) at (2,-0.4) [rectangle] {$z_2$};
			\node (31) at (3,1.2) [rectangle] {$z_{11}$};
			\node (32) at (3,0.6) [rectangle] {$z_{12}$};
			\node (33) at (3,0.1) [rectangle] {$z_{13}$};
			\node (34) at (3,-0.5) [rectangle] {$z_{21}$};
			\node (35) at (3,-1) [rectangle] {$z_{22}$};
			\node (41) at (4,1.3) [rectangle] {$z_{111}$};
			\node (42) at (4,0.95) [rectangle] {$z_{121}$};
			\node (43) at (4,0.55) [rectangle] {$z_{122}$};
			\node (44) at (4,0.15) [rectangle] {$z_{131}$};
			\node (45) at (4,-0.35) [rectangle] {$z_{211}$};
			\node (46) at (4,-0.75) [rectangle] {$z_{212}$};
			\node (47) at (4,-1.15) [rectangle] {$z_{221}$};
			\node (5) at (4.5,0) [rectangle] {$\boldsymbol{\cdots}$};
			
			\draw[-latex,thick] (1) .. controls (1.3,.6) and (.7,.6) .. (1) node[pos=.5, inner sep=0.5pt, anchor=south] {$\beta_\epsilon$};
			\draw[-latex,thick] (21) .. controls (2.3,1) and (1.7,1) .. (21) node[pos=.5, inner sep=0.5pt, anchor=south] {$\beta_1$};
			\draw[-latex,thick] (22) .. controls (2.3,0.2) and (1.7,0.2) .. (22) node[pos=.5, inner sep=0.5pt, anchor=south] {$\beta_2$};
			\draw[-latex,thick] (31) .. controls (3.2,1.6) and (2.8,1.6) .. (31) node[pos=.5, inner sep=0.5pt, anchor=south] {$\beta_{11}$};
			\draw[-latex,thick] (32) .. controls (3.2,1) and (2.8,1) .. (32) node[pos=.5, inner sep=0.5pt, anchor=south] {}; 
			\draw[-latex,thick] (33) .. controls (3.2,0.5) and (2.8,0.5) .. (33) node[pos=.5, inner sep=0.5pt, anchor=south] {}; 
			\draw[-latex,thick] (34) .. controls (3.2,-.1) and (2.8,-.1) .. (34) node[pos=.5, inner sep=0.5pt, anchor=south] {}; 
			\draw[-latex,thick] (35) .. controls (3.2,-.6) and (2.8,-.6) .. (35) node[pos=.5, inner sep=0.5pt, anchor=south] {}; 
			\draw[-latex,thick] (41) .. controls (4.2,1.6) and (3.8,1.6) .. (41) node[pos=.5, inner sep=0.5pt, anchor=south] {}; 
			\draw[-latex,thick] (42) .. controls (4.2,1.25) and (3.8,1.25) .. (42) node[pos=.5, inner sep=0.5pt, anchor=south] {}; 
			\draw[-latex,thick] (43) .. controls (4.2,0.85) and (3.8,0.85) .. (43) node[pos=.5, inner sep=0.5pt, anchor=south] {}; 
			\draw[-latex,thick] (44) .. controls (4.2,0.45) and (3.8,0.45) .. (44) node[pos=.5, inner sep=0.5pt, anchor=south] {}; 
			\draw[-latex,thick] (45) .. controls (4.2,0.05) and (3.8,0.05) .. (45) node[pos=.5, inner sep=0.5pt, anchor=south] {}; 
			\draw[-latex,thick] (46) .. controls (4.2,-.45) and (3.8,-.45) .. (46) node[pos=.5, inner sep=0.5pt, anchor=south] {}; 
			\draw[-latex,thick] (47) .. controls (4.2,-.85) and (3.8,-.85) .. (47) node[pos=.5, inner sep=0.5pt, anchor=south] {}; 
			
			\draw[-latex,thick] (1) -- (21) node[pos=0.5,inner sep=0.5pt,above=1pt]  {$\alpha_1$};
			\draw[-latex,thick] (1) -- (22) node[pos=0.5,inner sep=0.5pt,above=1pt]  {$\alpha_2$};
			\draw[-latex,thick] (21) -- (31) node[pos=0.45,inner sep=0.5pt,above=3pt] 
			{$\alpha_{11}$};
			\draw[-latex,thick] (21) -- (32) node[pos=0.6,inner sep=0.5pt,above=1pt]  {$\alpha_{12}$};
			\draw[-latex,thick] (21) -- (33) node[pos=0.7,inner sep=0.5pt,above=1pt] 	{$\alpha_{13}$};
			\draw[-latex,thick] (22) -- (34) node[pos=0.5,inner sep=0.5pt,above=1pt]  {$\alpha_{21}$};
			\draw[-latex,thick] (22) -- (35) node[pos=0.7,inner sep=0.5pt,above=1.2pt]  {$\alpha_{22}$};
			\draw[-latex,thick] (31) -- (41) node[pos=0.5,inner sep=0.5pt,above=1pt] {$\alpha_{111}$};
			\draw[-latex,thick] (32) -- (42) node[pos=0.5,inner sep=0.5pt,above=1pt] {};
			\draw[-latex,thick] (32) -- (43) node[pos=0.5,inner sep=0.5pt,above=1pt] {};
			\draw[-latex,thick] (33) -- (44) node[pos=0.5,inner sep=0.5pt,above=1pt] {};
			\draw[-latex,thick] (34) -- (45) node[pos=0.5,inner sep=0.5pt,above=1pt]  {$\alpha_{211}$};
			\draw[-latex,thick] (34) -- (46) node[pos=0.5,inner sep=0.5pt,above=1pt] {};
			\draw[-latex,thick] (35) -- (47) node[pos=0.5,inner sep=0.5pt,above=1pt] {};
			\node at (2.5,-1.5) {\textit{The associated meagre graph $E$}};
		\end{tikzpicture}
		\label{fig:graph-e}
		\caption{The meagre graph $E$ associated to a tree $\I$} 
	\end{figure}
	
	Note that $E$ is row-finite. We also see that the graph $E$ has two "types" of edges; namely, the edges that join a parent with one of its children (type $\alpha$) and the edges with the same source and range (the loops, which we call of type $\beta$). Note that any edge of type $\alpha$ is uniquely determined by its range, but, in the sequel, often it will be convenient to use the double-index notation:  $\alpha_{p(j),j}$ ($j\in \I$). Even more, whenever we write $\alpha_{ij}$ we tacitly assume that $i=p(j)$, equivalently $j\in \CH_i$.
	
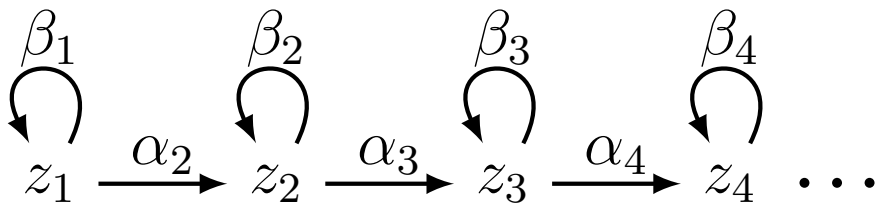
\begin{figure}[h]
		\begin{tikzpicture}[scale=1.5]
			
			\node (1) at (1,0) [rectangle] {$z_1$};
			\node (2) at (2,0) [rectangle] {$z_2$};
			\node (3) at (3,0) [rectangle] {$z_3$};
			\node (4) at (4,0) [rectangle] {$z_4$};
			\node (5) at (4.5,0) [rectangle] {$\boldsymbol{\cdots}$};
			
			\draw[-latex,thick] (1) -- (2) node[pos=0.5,inner sep=0.5pt,above=1pt] {$\alpha_2$};
			\draw[-latex,thick] (2) -- (3) node[pos=0.5,inner sep=0.5pt,above=1pt] {$\alpha_3$};
			\draw[-latex,thick] (3) -- (4) node[pos=0.5,inner sep=0.5pt,above=1pt] {$\alpha_4$};
			
			\draw[-latex,thick] (1) .. controls (1.3,.6) and (.7,.6) .. (1) node[pos=.5, inner sep=0.5pt, anchor=south] {$\beta_1$};
			\draw[-latex,thick] (2) .. controls (2.3,.6) and (1.7,.6) .. (2) node[pos=.5, inner sep=0.5pt, anchor=south] {$\beta_2$};
			\draw[-latex,thick] (3) .. controls (3.3,.6) and (2.7,.6) .. (3) node[pos=.5, inner sep=0.5pt, anchor=south] {$\beta_3$};
			\draw[-latex,thick] (4) .. controls (4.3,.6) and (3.7,.6) .. (4) node[pos=.5, inner sep=0.5pt, anchor=south] {$\beta_4$};
			
		\end{tikzpicture}
		\caption{The row-finite graph $E$ associated to $\I=\N$} 
		\label{fig:graph-for-N}
	\end{figure}

	For $\I=\N$ the graph $E$ simplifies to a line graph with loops, see Figure \ref{fig:graph-for-N}. 
	(We note that the two-sided version of the graph above, corresponding to $\Z$, appears in \cite[Example 3.10]{kpr}.)
	
	\medskip
	Now, let us consider the graph C$^*$-algebra associated to $E$, $C^*(E)$. For the sake of clarity, we will use the names of the vertices and edges (and paths) of $E$ also to denote the corresponding projections and partial isometries in $C^*(E)$. The graph C$^*$-algebra $C^*(E)$ is thus generated by the family of mutually orthogonal projections $\{z_i\colon i\in \I\}$ and partial isometries $\{\alpha_i,\beta_i\colon i\in \I\}$ which, for any $i\in \I$, satisfy
	\begin{align}
		\label{cke1} \alpha_{ij}^*\alpha_{ij} & = z_j \quad \mbox{for} \quad j\in \CH_i, \\
		\label{cke2} \beta_i^*\beta_i &= z_i, \\
		\label{cke3} \beta_i\beta_i^* + \sum_{j\in \CH_i}\alpha_{ij}\alpha_{ij}^* &= z_i.
	\end{align}
	Note that we are using the older convention of graph algebras. 
	
	It follows immediately from \eqref{cke3} that 
	$$\alpha_{ij}\alpha_{ij}^*\leq z_{p(j)}, \qquad \beta_i\beta_i^*\leq z_i.$$
	Using the standard graph-algebra techniques we can also show that for $i\in \I$ we have
	\begin{align} 
		\label{eq_relations_in_CE1}
		&z_i\alpha_{ij} = \alpha_{ij}, \quad \alpha_{ij}z_{j}=\alpha_{ij}, \\
		\label{eq_relations_in_CE2}
		&z_i\beta_j =\delta_{ij}\beta_j,  \quad \beta_iz_i=\beta_i \quad \mbox{ for }  j\in \CH_i, \\
		\label{eq_relations_in_CE3}
		&\alpha_{ij}^*\beta_i=0, \quad \alpha_{ij}^*\alpha_{ik}=0 \quad \mbox{ for } j,k\in \CH_i, j\neq k, \\
		\label{eq_relations_in_CE4}
		&\alpha_{ij}\alpha_{kl}^*=0, \quad \alpha_{ij}\beta_l^* = 0, \quad \beta_j\beta_l^*=0 \mbox{ for } j\neq l.
	\end{align}
	
	For $i,j\in \I$ with $i\prec j$ there exists a unique path on the tree $\I$ joining $i$ and $j$, that is, there exists a sequence $(i_1,i_2,\ldots, i_{n-1},i_n)$ such that $i_1=i$, $i_n=j$ and $p(i_{k+1})=i_k$ for $k=1,\ldots,n-1$. We denote by $\alpha_{i\to j}$ the unique path in $E^*$ (and equivalently in $C^*(E)$) such that  $s(\alpha_{i\to j})=z_i$, $r(\alpha_{i\to j})=z_j$ and such that it does not passes through any edge of type $\beta$, i.e.
	\begin{equation}
		\alpha_{i\to j}:=\alpha_{i,i_2}\alpha_{i_2,i_3}\ldots \alpha_{i_{n-1},j}.
	\end{equation}
	
	\begin{lemma} \label{lem_alpha-star-alpha}
		Let $i,j,l\in \I$, $i\prec j$ and $i\prec l$. We have
		\begin{align*}
			(\alpha_{i\to j})^* \alpha_{i\to l} & = 
			\begin{cases}
				z_j & \mbox{if } j=l, \\
				\alpha_{j\to l} & \mbox{if } j\prec l, \\
				(\alpha_{l\to j})^* & \mbox{if } j\succ l, \\
				0 & \mbox{if } j \not\sim l.
			\end{cases}
		\end{align*}
	\end{lemma}
	
	\begin{proof}
		Let $i \to j = (i,i_2,\ldots,i_{n-1},j)$ and $i \to l = (i,k_2,\ldots,k_{m-1},l)$. Assume first that $j=l$. Then $n=m$ and 
		\begin{align*}
			(\alpha_{i\to j})^* \alpha_{i\to j} & = \alpha_{i_{n-1},j}^*\ldots \alpha_{i_2,i_3}^* \alpha_{i,i_2}^* \alpha_{i, i_2}\alpha_{i_2,i_3}\ldots \alpha_{i_{n-1},j}
			\\ & = \alpha_{i_{n-1},j}^*\ldots \alpha_{i_2,i_3}^* \underbrace{(\alpha_{i,i_2}^* \alpha_{i, i_2})}_{z_{i_2}}\alpha_{i_2,i_3}\ldots \alpha_{i_{n-1},j}
			\\ & \stackrel{\eqref{cke1}}{=} \alpha_{i_{n-1},j}^*\ldots (\alpha_{i_2,i_3}^* \alpha_{i_2,i_3})\ldots \alpha_{i_{n-1},j} 
			\\ & = \ldots = \alpha_{i_{n-1},j}^*\alpha_{i_{n-1},j} = z_j.
		\end{align*}
		Assume {next} that  $j \not\sim l$. This means that $j$ and $l$ lies on two different branches that start from $i$. Let us denote by $p$ the index of the last common point on the paths $i\to j$ and $i\to l$, that is, $p$ is such that  $i_s=k_s$ for $s=1,2,\ldots, p$ and $i_{p+1}\neq k_{p+1}$. Then
		\begin{align*}
			(\alpha_{i\to j})^* \alpha_{i\to l} & = \alpha_{i_{n-1},j}^*\ldots \alpha_{i_p,i_{p+1}}^*\ldots\alpha_{i_2,i_3}^* \alpha_{i,i_2}^* \alpha_{i, i_2}\ldots \alpha_{i_p,k_{p+1}}\ldots \alpha_{k_{m-1},l}
			\\&= \alpha_{i_{n-1},j}^*\ldots (\alpha_{i_p,i_{p+1}}^* \alpha_{i_p,k_{p+1}})\ldots \alpha_{k_{m-1},l}
			= 0 \quad \mbox{ by \eqref{eq_relations_in_CE3}}.
		\end{align*}
		Assume now that $j\prec l$. Then the path from $i$ to $l$ passes through $j$, so is of the form $(i,i_2,\ldots, i_{n-1},j, j_{n+1},\ldots, j_{m-1},l)$.
		Consequently, 
		\begin{align*}
			(\alpha_{i\to j})^* \alpha_{i\to l} & = (\alpha_{i_{n-1},j}^*\ldots \alpha_{{i_{n-1},j}}^*\ldots\alpha_{i_2,i_3}^* \alpha_{i,i_2}^* \alpha_{i, i_2}\ldots \alpha_{i_{n-1},j}) \alpha_{j,j_{n+1}} \ldots \alpha_{j_{m-1},l}
			\\&= z_j \alpha_{j,j_{n+1}} \ldots \alpha_{j_{m-1},l}
			= \alpha_{j,j_{n+1}} \ldots \alpha_{j_{m-1},l} =\alpha_{j\to l}.
		\end{align*}
		Finally, by the same calculation, if $j\succ l$, then we get 
		\begin{align*}
			(\alpha_{i\to j})^* \alpha_{i\to l} & =\alpha_{i_{m-1},j}^* \ldots \alpha_{l,i_{n+1}}^*(\alpha_{i_{n-1},l}^*\ldots \alpha_{i_2,i_3}^* \alpha_{i,i_2}^* \alpha_{i, i_2}\ldots \alpha_{i_{n-1},l})   
			= (\alpha_{l\to j})^*. \qedhere
		\end{align*}
	\end{proof}
	\begin{defi} For $i\in \I$ we define
		\begin{align*}
			S_i :&= \alpha_{\e\to i}  \beta_i (\alpha_{\e\to i})^* \\
			p_i :&= S_i S_i^*, \\
			q_i :&= S_i^* S_i,
		\end{align*}
		where $\e$ is the root of $\I$.
	\end{defi}
	
	It follows from Lemma \ref{lem_alpha-star-alpha} and \eqref{eq_relations_in_CE2} that 
	\begin{equation}\label{eq_formula_for_pi}
		p_i = \alpha_{\e\to i}  \beta_i z_i \beta_i^* (\alpha_{\e\to i})^* = \alpha_{\e\to i}  \beta_i\beta_i^* (\alpha_{\e\to i})^*.
	\end{equation}
	Similarily, note that 
	\begin{equation}\label{eq_formula_for_si*si}
		q_i=S_i^* S_i = \alpha_{\e\to i}  \beta_i^*\beta_i (\alpha_{\e\to i})^* = 
		\alpha_{\e\to i}  z_i (\alpha_{\e\to i})^* = \alpha_{\e\to i} (\alpha_{\e\to i})^*.
	\end{equation}
	
	Our aim now is to show that the family $\{S_i\colon i\in \I\}$ and $\{p_i\colon i \in \I\}$ satisfy the relations (EL1)-(EL4) of the Exel-Laca algebra. The relations $p_i = S_i S_i^*$ and $q_i = S_i^* S_i$ hold by definition.
	
	\begin{lemma} \label{lem_si-star-sj}
		For $i,j\in \I$ and $i\neq j$ we have $S_i^* S_j =0$.
	\end{lemma}
	\begin{proof}
		By Lemma \ref{lem_alpha-star-alpha} and the formula \eqref{eq_relations_in_CE3}, for $i\neq j$, 
		\begin{align*}
			S_i^* S_j &= 
			\alpha_{\e\to i}  \beta_i^* (\alpha_{\e\to i})^*\alpha_{\e\to j}  \beta_j (\alpha_{\e\to j})^*
			\\ & = 
			\begin{cases}
				\alpha_{\e\to i}  \beta_i^* \alpha_{i\to j} \beta_j (\alpha_{\e\to j})^*& \mbox{if } i\prec j, \\
				\alpha_{\e\to i}  \beta_i^* (\alpha_{j\to i})^* \beta_j (\alpha_{\e\to j})^*& \mbox{if } i\succ j, \\
				0 & \mbox{if } i\not\sim j.
			\end{cases}
			\\ & = 
			\begin{cases}
				\alpha_{\e\to i}  \underbrace{\beta_i^* \alpha_{i,i_2}}_{=(\alpha_{i,i_2}^* \beta_i)^* =0}  \ldots \alpha_{i_n,j} \beta_j (\alpha_{\e\to j})^*& \mbox{if } i\prec j, \\
				\alpha_{\e\to i}  \beta_i^* \alpha_{j_m,i}^*\ldots \underbrace{\alpha_{j,j_2} ^*\beta_j}_{=0} (\alpha_{\e\to j})^*& \mbox{if } i\succ j, \\
				0 & \mbox{if } i\not\sim j.
			\end{cases}
			\\ & = 0. \qedhere
		\end{align*}
	\end{proof}
	
	\begin{cor} \label{cor_el2}
		The family $\{ p_i : i \in \I \}$ satisfies condition (EL2), that is if $i,j\in \I$ and $i\neq j$, then $p_i p_j = 0$.
	\end{cor}
	
	\begin{proof}
		We have $p_i p_j = S_i (S_i^* S_j) S_j^* = 0$ by Lemma \ref{lem_si-star-sj}.
	\end{proof}
	
	\begin{lemma}\label{lem-el1}
		The family $\{ q_i : i \in \I \}$ satisfies condition (EL1), that is $\{ S_i^* S_i : i \in \I \}$ commute.
	\end{lemma}
	
	\begin{proof}
		
		By \eqref{eq_formula_for_si*si} and Lemma \ref{lem_alpha-star-alpha}, for $i\neq j$, 
		\begin{align*}
			(S_i^* S_i)(S_j^* S_j)& = \alpha_{\e\to i}  (\alpha_{\e\to i})^*\alpha_{\e\to j}  (\alpha_{\e\to j})^*
			\\ & = 
			\begin{cases}
				\alpha_{\e\to i} \alpha_{i\to j} (\alpha_{\e\to j})^*=\alpha_{\e\to j} (\alpha_{\e\to j})^*& \mbox{if } i\prec j, \\
				\alpha_{\e\to i} (\alpha_{j\to i})^*(\alpha_{\e\to j})^*=\alpha_{\e\to i} (\alpha_{\e\to i})^*& \mbox{if } i\succ j, \\
				0 & \mbox{if } i\not\sim j.
			\end{cases}
			\\ & = 
			\begin{cases}
				\alpha_{\e\to k} (\alpha_{\e\to k})^*& \mbox{if } i\sim j, \ k=\max\{i,j\},\\
				0 & \mbox{if } i\not\sim j.
			\end{cases}
		\end{align*}
		Since the result is symmetric with respect to the indices $i$ and $j$, the statement follows.
	\end{proof}

	\begin{lemma}\label{lem-el3}
		The families {$\{ q_i : i \in \I \}$} and $\{ p_i : i \in \I \}$ satisfy condition (EL3), that is
		${q_i} p_j = \begin{cases} p_j &\text{ if } i\preceq j, \\ 0 &\text{ if } i\succ j \mbox{ or } i\not\sim j. \end{cases}$
	\end{lemma}
	
	\begin{proof}
		We use \eqref{eq_formula_for_si*si}, \eqref{eq_formula_for_pi} and Lemma \ref{lem_alpha-star-alpha}:
		\begin{align*}
			S_i^* S_i p_j &= \alpha_{\e\to i} (\alpha_{\e\to i})^* \alpha_{\e\to j}  \beta_j\beta_j^* (\alpha_{\e\to j})^*
			= \begin{cases}
				\alpha_{\e\to i}z_j\beta_j\beta_j^* (\alpha_{\e\to j})^* & \mbox{if } i=j, \\
				\alpha_{\e\to i}\alpha_{i\to j}\beta_j\beta_j^* (\alpha_{\e\to j})^* & \mbox{if } i\prec j, \\
				\alpha_{\e\to i}(\alpha_{j\to i})^*\beta_j\beta_j^* (\alpha_{\e\to j})^* & \mbox{if } i\succ j, \\
				0 & \mbox{if } i\not\sim j.
			\end{cases}
			\\ & = \begin{cases}
				\alpha_{\e\to j}\beta_j\beta_j^* (\alpha_{\e\to j})^*=p_j & \mbox{if } i=j, \\
				\alpha_{\e\to j}\beta_j\beta_j^* (\alpha_{\e\to j})^*=p_j & \mbox{if } i\prec j, \\
				\alpha_{\e\to i}(\alpha_{j\to i})^*\beta_j\beta_j^* (\alpha_{\e\to j})^*\stackrel{(\star)}{=}0 & \mbox{if } i\succ j, \\
				0 & \mbox{if } i\not\sim j.
			\end{cases}
			.
		\end{align*}
		The equality ($\star$) follows from the fact that, when $i\succ j$, the path from $\e$ to $i$ passes through $j$, so is of the form $(\e,i_2,\ldots, i_{p-1},j,i_{p+1},\ldots, i_{n-1}, i)$. hence 
		\begin{align*}
			(\alpha_{j\to i})^*\beta_j &=
			\alpha_{j,i_{p+1}}\ldots \alpha_{i_{n-1}, i}\alpha_{i_{n-1}, i}^* \ldots \underbrace{\alpha_{j,i_{p+1}}^*\beta_j}_{=0}=0 
		\end{align*}
		because of \eqref{eq_relations_in_CE4}.
	\end{proof}

	\begin{lemma} \label{lem_sum}
		For any $i\in \I$ we have 
		\begin{align}
			S_i^* S_i &= p_i+ \sum_{j\in \CH_i} S_j^*S_j \notag \\
			\noalign{or equivalently,}
			q_i &= p_i+ \sum_{j \in \CH_i} q_j. \label{eq_lem_sum}
		\end{align} 
		In particular, $q_j \leq q_i$ for any $j\in \CH_i$.
	\end{lemma}
	
	\begin{proof}
		If $j\in \CH_i$ then $\alpha_{e\to j} = \alpha_{\e \to i}\alpha_{ij}$, hence
		\begin{align*}
			\sum_{j\in \CH_i} S_j^*S_j &= \sum_{j\in \CH_i} \alpha_{\e\to j} (\alpha_{\e\to j})^*
			= \alpha_{\e\to i} (\sum_{j\in \CH_i} \alpha_{ij}\alpha_{ij}^*) (\alpha_{\e\to i})^*
			\\
			& \stackrel{\eqref{cke3}}{=} \alpha_{\e\to i} (z_i-\beta_i\beta_i^*) (\alpha_{\e\to i})^*
			\\
			& \stackrel{\eqref{eq_relations_in_CE1}}{=} \alpha_{\e\to i} (\alpha_{\e\to i})^*
			- \alpha_{\e\to i} \beta_i\beta_i^* (\alpha_{\e\to i})^*
			\\
			& \stackrel{\eqref{eq_formula_for_pi}, \eqref{eq_formula_for_si*si}}{=} S_i^*S_i
			- p_i. \qedhere
		\end{align*}
	\end{proof}

	\begin{lemma} \label{lem_el4-prep}
		The projections $\{p_i\colon i\in \I\}$ and $\{q_i\colon i\in \I\}$satisfy the following relations:
		\begin{align}
			\label{eq-projections-q1}
			q_wq_z &=
			\begin{cases}
				{q_{\max\{z,w\}},} & {\mbox{ if } w \sim z;}\\ 
				0, & \mbox{ if } w \not\sim z;
			\end{cases}, 
			\\ 
			\label{eq-projections-q2}
			p_w(1-q_z) &=p_w \ \  \mbox{ if } w \prec z \mbox{ or } w \not\sim z;
			\\
			\label{eq-projections-q3}
			q_w(1-q_z) &=
			\begin{cases}
				0, &  \mbox{ if } w\succeq z, \\
				q_w, & \mbox{ if } w \not\sim z,\\
				\displaystyle \sum_{s\in [w,z)} \big( p_s + \!\!\!\!\sum_{r\in \CH_s, r \not\in [w,z]} \!\!\!\! q_r\big), & \mbox{ if } w \prec z;
			\end{cases}
		\end{align}
	\end{lemma}
	
	\begin{proof}
		Assume first that $w \prec z$. It follows from Lemma \ref{lem_sum} that $q_w=S_w^*S_w\geq S_z^*S_z=q_z$ whenever $z\in \CH_i$. By induction, $q_w\geq q_z$, i.e.\ $q_zq_w=q_wq_z=q_z$, for all $w\preceq z$. 
		
		Assume now that $w \not\sim z$. Then, by \eqref{eq_formula_for_si*si} and Lemma \ref{lem_alpha-star-alpha}
		$$q_wq_z= \alpha_{\e\to w} [(\alpha_{\e\to w})^* \alpha_{\e\to z}] (\alpha_{\e\to z})^*=0.$$
		
		Formula \eqref{eq-projections-q2} follows from Lemma \ref{lem-el3}: since for $w \prec z$ or $w \not\sim z$ we have $q_zp_w=0$, hence also $p_wq_z=0$, so 
		$p_w(1-q_z)=p_w$.

		As for \eqref{eq-projections-q3}, the first two lines follow from \eqref{eq-projections-q1} and Lemma \ref{lem-el1}. So now assume $w\prec z$ and consider first the simplest case, namely that $z\in \CH_w$. Then 
		\begin{align*}
			q_w(1-q_z) &= \alpha_{\e\to w} (\alpha_{\e\to w})^* - \alpha_{\e\to z} (\alpha_{\e\to z})^* =
			\alpha_{\e\to w} [z_w-\alpha_{wz}\alpha_{wz}^*](\alpha_{\e\to w})^*
			\\ &= 
			\alpha_{\e\to w} \left(\beta_w\beta_w^* + \sum_{r\in \CH_w\setminus\{z\}}\alpha_{wr}\alpha_{wr}^*\right)(\alpha_{\e\to w})^*
			\\ &= 
			p_w +\sum_{r\in \CH_w\setminus\{z\}} \alpha_{\e\to r}(\alpha_{\e\to r})^*
			= 
			p_w +\!\!\sum_{r\in \CH_w\setminus\{z\}}\!\! q_r.
		\end{align*} 
		When {$[w,z]=\{w=w_1,w_2,\ldots,w_{k},w_{k+1}=z\}$}, then (due to $w_s\prec w_{s+1}$ for $s=1,\ldots,k$),
		\begin{align*}
			\sum_{s=1}^{k} q_{w_s}(1-q_{w_{s+1}}) & = \sum_{s=1}^{k} (q_{w_s}-q_{w_s}q_{w_{s+1}}) =\sum_{s=1}^{k} (q_{w_s}- q_{w_{s+1}}) = q_w-q_z = q_w(1-q_z).
		\end{align*}
		Hence
		\begin{align*}
			q_w(1-q_z) &= \sum_{s=1}^{k} q_{w_s}(1-q_{w_{s+1}})
			= \sum_{s=1}^{k} \big( p_{w_s} +\!\!\sum_{r\in \CH_{w_s}\setminus\{w_{s+1}\}}\!\! q_r \big). \qedhere
		\end{align*}
	\end{proof}
	
	Now we will verify that the last relation we wrote for $C^*(E)$ actually is equivalent to the Exel-Laca version of the Cuntz-Krieger relation.
	
	\begin{lemma} \label{lem_el4}
		The Exel-Laca condition (EL4) holds for $\{S_i\colon i\in \I\}$. 
	\end{lemma}
	
	\begin{proof}
		Recall that the Exel-Laca condition states that for finite sets $X,Y \subseteq \I$ such that  $J_{X,Y}=\{ j\in \I : x \preceq j \prec y \text{ for all } x \in X, y \in Y \}$ is finite we have 
		\begin{equation} \label{eq_el4-lemma}
			\bigl(\prod_{x \in X} q_x \bigr ) \prod_{y \in Y} (1 - q_y) = \sum_{j\in J_{X,Y}} p_j.
		\end{equation}
        The proof goes along similar lines as the proof of Lemma \ref{lem_bam_el4_almost}, except that we work with abstract elements instead of operators. We let $X$ and $Y$ denote finite subsets of $\mathtt{I}$.

        As explained in Section \ref{sec_exel-laca}, (EL4$_{\emptyset,\emptyset}$) is vacuously satisfied since $J_{\emptyset,\emptyset}$ is infinite, due to the leaflessness assumption on $\I$. The same assumption (with $X$ nonempty) implies that $J_{X,\emptyset}$ is either infinite or empty. If $J_{X,\emptyset}$ is empty, then $X$ has at least two noncomparable elements, say $x_1$ and $x_2$. But then according to \eqref{eq-projections-q1}, 
        $$\prod_{x\in X} q_x = q_{x_1}q_{x_2} \prod_{x\in X\setminus \{x_1,x_2\}} q_x =0 = \sum_{j\in \emptyset} p_j.$$
Therefore (EL$_{X, \emptyset}$) holds.
        
Now we consider (EL4$_{X,Y}$) with $Y$ nonempty (but $X$ possibly empty). If $X$ is linear and nonempty we let $\x$ denote the maximum element of $X$, while if $X = \emptyset$ we let $\x = \e$ (we will consider that the empty set is linear). Let us first consider the case that $J_{X,Y} = \emptyset$. We know that if $X$ is not linear, i.e.\ if $X$ contains two noncomparable elements, then $J_{X,Y} = \emptyset$. Otherwise, if $X$ is linear then $J_{X,Y} = \emptyset$ if and only if there exists $y \in Y$ with $y \preceq \x$. The right hand-side of \eqref{eq_el4-lemma} vanishes as a sum over the empty set. So let us focus on the left hand-side of \eqref{eq_el4-lemma} and introduce the notation: 
        $$L_{X,Y} : = \prod_{x \in X} q_x  \prod_{y \in Y} (1 - q_y).$$ 
If $X$ is not linear, then $L_{X,Y}$ includes the product of two noncomparable $q$'s, hence vanishes {by \eqref{eq-projections-q1}}. If $X$ is linear, then there must be $y\in Y$ such that $y\preceq \x$. Then, again by \eqref{eq-projections-q1}, $q_{\x}(1-q_y)=0$, and so $L_{X,Y}=0$.

Now we assume that $J_{X,Y} \not= \emptyset$. Note that $J_{X,Y}$ is infinite if and only if $X$ is linear and there exists an infinite directed path from $\x$ that does not pass through any element of $Y$. Since we need not consider the case that $J_{X,Y}$ is infinite, we may assume that each infinite directed path from $\x$ passes through an element of $Y$. We let $Y_0$ denote the subset of those $y \in Y$ such that $y$ lies on an infinite directed path from $\x$. We let  $\hat{Y}$ denote the set of minimal elements of $Y_0$. Thus each infinite directed path from $\x$ passes through a unique element of $\hat{Y}$. Moreover,
\begin{align}
J_{X,Y} &= \{ j\in \I : \x \preceq j \prec y \text{ for all }  y \in \hat{Y} \} \notag \\
&= \{ w \in I : w \succeq \x \text{ and } [\x,w] \cap \hat{Y} = \emptyset \}. \label{eqn JXY}
\end{align}

We will use the following notations. Let
\begin{align*}
B_n &= \{w \in I : \x \preceq w \text{ and dist}(\x,w) \le n \} \\
C_n &= \{ w \in B_n : \text{ dist}(\x,w) = n \}.
\end{align*}
Using \eqref{eq_lem_sum} repeatedly we have
\begin{align*}
q_\x &= p_\x + \sum_{w_1 \in \CH_{\x}} q_{w_1} \\
&= p_\x + \sum_{w_1 \in \CH_{\x} \cap \hat{Y}} q_{w_1} + \sum_{w_1 \in \CH_{\x} \setminus \hat{Y}} p_{w_1} + \sum_{w_1 \in \CH_{\x} \setminus \hat{Y}} \sum_{w_2 \in \CH_{w_1}} q_{w_2} \\
&= \sum_{\substack{w \in B_1 \\ [\x,w] \cap \hat{Y} = \emptyset}} p_w + \sum_{w \in C_1 \cap \hat{Y}} q_w + \sum_{\substack{w \in C_2 \\ [\x,w) \cap \hat{Y} = \emptyset}} q_w \\
&= \sum_{\substack{w \in B_1 \\ [\x,w] \cap \hat{Y} = \emptyset}} p_w + \sum_{w \in C_1 \cap \hat{Y}} q_w  + \sum_{w \in C_2 \cap \hat{Y}} q_w + \sum_{\substack{w \in C_2 \\ [\x,w] \cap \hat{Y} = \emptyset}} q_w. \\
\noalign{We can rewrite the last term as}
\sum_{\substack{w \in C_2 \\ [\x,w] \cap \hat{Y} = \emptyset}} q_w
&= \sum_{\substack{w \in C_2 \\ [\x,w] \cap \hat{Y} = \emptyset}} p_w + \sum_{\substack{w \in C_2 \\ [\x,w] \cap \hat{Y} = \emptyset}} \sum_{w' \in \CH_w} q_{w'}. \\
\noalign{Then}
q_\x &= \sum_{\substack{w \in B_2 \\ [\x,w] \cap \hat{Y} = \emptyset}} p_w + \sum_{w \in C_1 \cap \hat{Y}} q_w  + \sum_{w \in C_2 \cap \hat{Y}} q_w + \sum_{\substack{w \in C_3 \\ [\x,w) \cap \hat{Y} = \emptyset}} q_w \\
&= \sum_{\substack{w \in B_2 \\ [\x,w] \cap \hat{Y} = \emptyset}} p_w + \sum_{w \in B_2 \cap \hat{Y}} q_w  + \sum_{\substack{w \in C_3 \\ [\x,w) \cap \hat{Y} = \emptyset}} q_w.
\end{align*}
Let $n = \max_{y \in \hat{Y}} \bigl( \text{dist} (\x,y) \bigr)$. Then $B_n \cap \hat{Y} = \hat{Y}$. We may continue the above calculation to get
\begin{align}
q_\x &= \sum_{\substack{w \succeq \x \\ [\x,w] \cap \hat{Y} = \emptyset}} p_w + \sum_{w \in \hat{Y}} q_w + \sum_{\substack{w \in C_{n+1} \\ [\x,w) \cap \hat{Y} = \emptyset}} q_w \notag \\
&= \sum_{w \in J_{X,Y}} p_w + \sum_{w \in \hat{Y}} q_w + \sum_{\substack{w \in C_{n+1} \\ [\x,w) \cap \hat{Y} = \emptyset}} q_w, \label{eqn q_a}
\end{align}
where the last equality follows from \eqref{eqn JXY}.

Now by \eqref{eq-projections-q1}, $q_x q_\x= q_\x$ for any $x\in X$ and so $\prod_{x \in X} q_x = q_\x$. Next consider $y \in Y$. We know that $y \preceq \x$ is impossible, since we are assuming that $J_{X,Y}$ is nonempty. If $y \succ \x$ then there is a unique element $y' \in \hat{Y}$ such that $y' \preceq y$. Then $(1 - q_y) (1 - q_{y'}) = 1 - q_{y'}$, by \eqref{eq-projections-q1}. On the other hand, if $y \not\sim \x$ then $q_\x (1 - q_y) = q_\x$, again by \eqref{eq-projections-q1}. Therefore
\begin{equation*}
\prod_{x \in X} q_x \prod_{y \in Y} (1 - q_y) = q_\x \prod_{y \in Y} (1 - q_y) = q_\x \prod_{y \in \hat{Y}} (1 - q_y).
\end{equation*}

Next we consider \eqref{eqn q_a}. Let $w \in J_{X,Y}$, and $y \in \hat{Y}$. Then either $w \prec y$ or $w \not\sim y$. In both cases, $p_w (1 - q_y) = p_w$ by \eqref{eq-projections-q2}, hence
\begin{equation} \label{eqn EL4 one}
p_w \prod_{y \in \hat{Y}} (1 - q_y) = p_w.
\end{equation}
Let $w \in \hat{Y}$. Then
\begin{equation} \label{eqn EL4 two}
q_w \prod_{y \in \hat{Y}} (1 - q_y) = q_w (1 - q_w) \prod_{y \in \hat{Y} \setminus \{ w \}} (1 - q_y) = 0.
\end{equation}
Finally, let $w \in C_{n+1}$ with $[\x,w) \cap \hat{Y} = \emptyset$. There is $y_0 \in \hat{Y}$ such that $y_0 \prec w$. Then $q_w \le q_{y_0}$, so
\begin{equation} \label{eqn EL4 three}
q_w \prod_{y \in \hat{Y}} (1 - q_y) = q_w (1 - q_{y_0}) \prod_{y \in \hat{Y} \setminus \{ y_0 \}} (1 - q_y) = 0.
\end{equation}
Now we multiply both sides of \eqref{eqn q_a} by $q_\x \prod_{y \in \hat{Y}} (1 - q_y)$. Using \eqref{eqn EL4 one}, \eqref{eqn EL4 two}, and \eqref{eqn EL4 three} we obtain \eqref{eq_el4-lemma}.
		\end{proof}
		
\begin{rem}
Note that the formula \eqref{eq_lem_sum}, that is 
$q_i = p_i+ \sum_{j\in \CH_i} q_j$, which we have used in the proof of (EL4),  in fact also follows from (EL4).
Indeed, assume (EL4) holds and take $X=\{i\}$ and $Y=\CH_i$. Then $J_{X,Y}=\{i\}$ is finite and $\hat{Y}=\CH_i$. Moreover, since $y_1,y_2\in Y$ with $y_1\neq y_2$ implies $y_1\not \sim y_2$, we also have $q_iq_j=0$, while for $j \in \CH_i$ we have $q_i q_j = q_j$ (this part of the proof of Lemma \ref{lem_el4-prep} does not depends on \eqref{eq_lem_sum}). Thus 
			\begin{equation*}
				p_i = q_i \prod_{j \in \CH_i} (1 - q_j) = q_i (1-\sum_{j\in \CH_i} q_j)
				= q_i - \sum_{j \in \CH_i} q_j.
			\end{equation*}
		\end{rem}
		
We are now ready for the main result of this section. 
\begin{thm} \label{thm_full_corner}
	Let $\I$ be a countable, locally finite, leafless, rooted tree with the natural out-order, and let $M=(m(i,j))_{i,j\in \I}$ be given by 
	$$m(i,j)=\begin{cases}
		1 & \mbox{ if }i \preceq j, \\
		0 & \mbox{ if }i \succ j \mbox{ or } i \not\sim j.
	\end{cases}$$
The Exel-Laca algebra $\O_M$ is $*$-isomorphic to a full corner of the graph algebra $C^*(E)$. More precisely, 
$$\O_M \cong C^*(\{ S_n : n \in \IN\})=z_\e C^*(E) z_\e.$$
\end{thm}
		
\begin{proof}
	It follows from Corollary \ref{cor_el2} and Lemmas \ref{lem-el1}, \ref{lem-el3}, \ref{lem_el4} that the family $\{S_n : n \in \I\}$ satisfies the Exel-Laca conditions (EL1)-(EL4). By the universal property of $\O_M$, there exists a surjective $*$-homomorphism $\rho: \O_M \ni s_i \mapsto S_i \in C^*(\{S_n : n \in \I\})$. Since ${\rm Gr}(M)$ has no terminal circuits, the uniqueness theorem for Exel-Laca algebra \cite[Corollary 13.2]{exellaca} applies, so $\rho$ is a $*$-isomorphism.
	
	Moreover, it is immediate to see that $C^*(\{ S_n : n \in \N\})\subseteq z_\e C^*(E) z_\e$. Indeed, due to $z_\e\alpha_{\e i_2}=\alpha_{\e i_2}$ for $i_2\in \CH_\e$, we have $S_i=z_\e S_i z_\e$ for any $n\in \IN$ and hence $p_i = z_\e(S_iz_\e S_i^*)z_\e$. So for any $i\in \I$, $p_i, S_i \in z_\e C^*(E) z_\e$. 
	
	To see that the reverse inclusion also holds, we observe that $z_\e C^*(E) z_\e $ is the $C^*$-algebra generated by elements of the form $\mu \nu^*$, where $\mu,\nu \in E^*$ satisfy $s(\mu) = s(\nu) = z_\e$ and $r(\mu) = r(\nu)=:d$. A typical pair of such elements is
	\begin{align*}
		\mu &= \alpha_{\e\to i_1} \beta_{i_1}^{k_1} \alpha_{i_1\to i_2} \beta_{i_2}^{k_2} \alpha_{i_2\to i_3} \cdots \alpha_{i_{m-1}\to i_m} \beta_{i_m}^{k_m} \alpha_{i_m\to d} \\
		\nu &= \alpha_{\e\to j_1} \beta_{j_1}^{l_1} \alpha_{j_1\to j_2} \beta_{j_2}^{l_2} \alpha_{j_2\to j_3} \cdots \alpha_{j_{m-1}\to j_m} \beta_{j_m}^{l_m} \alpha_{j_m\to d},
	\end{align*}
	for $1 \preceq i_1 \prec i_2 \prec \cdots \prec i_m \preceq d$ and $1 \preceq j_1 \prec j_2 \prec \cdots \prec j_n \preceq d$.
	So we need to show that any $\mu\nu^*$ can be expressed in terms of $S_i$'s and $p_i$'s. For that observe that by Lemma \ref{lem_alpha-star-alpha}
	\begin{align*}
		\mu &= \alpha_{\e\to i_1} \beta_{i_1}^{k_1} \underbrace{z_{i_1}} \alpha_{i_1\to i_2} \beta_{i_2}^{k_2} z_{i_2} \alpha_{i_2\to i_3} \cdots z_{i_{m-1}}\alpha_{i_{m-1}\to i_m} \beta_{i_m}^{k_m} z_{i_m}\alpha_{i_m\to d}
		\\&= \underbrace{\alpha_{\e\to i_1} \beta_{i_1}^{k_1} \alpha_{\e\to i_1}^*} \underbrace{\alpha_{\e\to i_1} \alpha_{i_1\to i_2}} \beta_{i_2}^{k_2} z_{i_2} \alpha_{i_2\to i_3} \cdots z_{i_{m-1}}\alpha_{i_{m-1}\to i_m} \beta_{i_m}^{k_m} z_{i_m}\alpha_{i_m\to d}
		\\&= S_{i_1}^{k_1} \alpha_{\e\to i_2} \beta_{i_2}^{k_2} z_{i_2} \alpha_{i_2\to i_3} \cdots z_{i_{m-1}}\alpha_{i_{m-1}\to i_m} \beta_{i_m}^{k_m} z_{i_m}\alpha_{i_m\to d}
		\\&= \ldots = S_{i_1}^{k_1} S_{i_2}^{k_2} \cdots S_{i_m}^{k_m} \alpha_{\e\to d}.
	\end{align*}
	Consequently, 
	\begin{align*}
		\mu\nu^* &= (S_{i_1}^{k_1} S_{i_2}^{k_2} \cdots S_{i_m}^{k_m} \alpha_{\e\to d})
		(S_{j_1}^{l_1} S_{j_2}^{l_2} \cdots S_{j_m}^{l_m} \alpha_{\e\to d})^*
		\\ & = S_{i_1}^{k_1} S_{i_2}^{k_2} \cdots S_{i_m}^{k_m} (\alpha_{\e\to d}\alpha_{\e\to d}^*) (S_{j_1}^{l_1} S_{j_2}^{l_2} \cdots S_{j_m}^{l_m})^*
		\\ & \stackrel{\eqref{eq_formula_for_si*si}}{=} S_{i_1}^{k_1} S_{i_2}^{k_2} \cdots S_{i_m}^{k_m} S_dS_d^* (S_{j_1}^{l_1} S_{j_2}^{l_2} \cdots S_{j_m}^{l_m})^* \in C^*(\{S_n : n \in \IN\}).
	\end{align*}
	
	Finally, for any $i \in I$ we have that $z_i = S_i^* S_i = S_i^* z_{\e} S_i$ is in the ideal generated by $z_{\e}$. Therefore $z_{\e}$ cuts out a full corner in $C^*(E)$.
\end{proof}

Putting together Theorems \ref{thm_exel_laca} and \ref{thm_full_corner}, we find a description of the algebra of bam-creators. 
\begin{cor}\label{cor_full_corner}
	Let $\I$ be a countable, locally finite, leafless, rooted tree with the natural out-order and let $E$ be the meagre graph associated to $\I$, see Definition \ref{def_meagre-graph}, and let $z_\e$ be the projection in $C^*(E)$ associated to the root.
	\begin{enumerate}
		\item 
		If $\I$ is linearly ordered, the C$^*$-algebra of bam-creators $\A(\I)$ is $*$-isomorphic to a full corner of the graph algebra $C^*(E)$: 
        $$\A(\I) \cong z_\e C^*(E) z_\e.$$  
		
		\item 
		If $\I$ is not linearly ordered, the C$^*$-algebra of bam-creators $\A(\I)$ is an essential unital extension by compacts of a full corner of the graph algebra $C^*(E)$: 
        $$0 \to \mathcal K (\I) \to \A(\I) \to z_\e C^*(E) z_\e \to 0.$$
	\end{enumerate}
\end{cor}

\section{Properties of the algebra of bam-creators for rooted trees}
\label{sec_properties}
Using the relation between $\A(\I)$ and $C^*(E)$ proved in the previous Section, and the know results for graph algebras, we are able to deduce many properties of $\A(\I)$.

\begin{thm}
	For any countable, locally finite, leafless, rooted tree $\I$ with the natural out-order, the algebra $\A(\I)$ is:
	\begin{enumerate}
		\item[(a)] not simple,
		\item[(b)] not purely infinite,
		\item[(c)] not of type I. 
	\end{enumerate} 
\end{thm}

\begin{proof}
Ad (a).	If $\I$ is not linearily ordered, $\mathcal K(\I)$ is a non-trivial ideal in $\A(\I)$ by Theorem \ref{thm_exel_laca}. 
	
If $\I$ is linearily ordered, then $\A(\I)\cong \O_M \cong z_eC^*(E)z_e$, where $E$ is the meagre graph associated to $M$ via Definition \ref{def_meagre-graph}.  For any vertex $z_i\in E^0$, the future of $z_i$, that is $H=\{z_j; j \in \I, j\geq i\}$ is a nonempty hereditary and saturated set in $E^0$, so it induces a non-trivial (gauge-invariant) ideal in $C^*(E)$, which proves $C^*(E)$ is not simple. Since full corners inherit the ideal structure from the original C$^*$-algebra, the same holds true for $\A(\I)$.  

Ad (b).	Assume $I$ is linearly ordered. \cite[Theorem 2.3(e)]{hs} gives three properties that together are equivalent to pure infiniteness for a graph algebra. One of these is property (K), which requires that for every vertex $v$, either $v$ does not lie on a circuit, or $v$ lies on at least two independent circuits. Since no vertex in $\I$ has this property, $C^*(E)$ is not purely infinite. As $C^*(E)$ and $\A(\I)$ are stably isomorphic, by Kirchberg-Rordam theorem \cite[Theorem 4.23]{kirror}, $\A(\I)$  is not purely infinite.

As for $\A(\I)$ when $\I$ is not linearly ordered, since it contains the compact operators as an ideal, it cannot be purely infinite (either directly from \cite[Definition 4.1]{kirror} or \cite[Proposition 4.3]{kirror}).

Ad (c). The proof goes via \cite[Lemma 3.8]{ephrem}. It states that if all cycles of $E$ are transitory, and if there is an infinite path $\lambda \in E^\infty$ such that infinitely many vertices on $\lambda$ emit multiple edges with range on $\lambda$, then $C^*(E)$ is not type I. The graph $E$ satisfies these hypotheses.
\end{proof}


Using our results, we can also study the $K$-theory of the bam-creators algebra. 
\begin{thm} \label{thm k theory}
	Let $\I$ be a countable, locally finite, leafless, rooted tree with the natural out-order, then the C$^*$-algebra of bam-creators $\A(\I)$ has the following K-groups:
	\begin{align*}
		K_0(\A(\I))&=\begin{cases}
			\Z, & \I \mbox{ linearly ordered} \\
			\Z^p, & \I \mbox{ not linearly ordered}, \ p=2+\sum_{i\in \I}(|\CH_i|-1) \\
		\end{cases}
		\\
		K_1(\A(\I))&=\{0\}. 
	\end{align*}
\end{thm}
\begin{proof}
	
	We first study the $K$-theory for $C^*(E)$ using \cite[Theorem 3.2]{RS03} or \cite[Theorem 6.1]{BHRS} with no irregular part. Let us define $B$ to be the adjacency matrix of $E$, that is 
	$$B(i,j):=\begin{cases}
		1 & \mbox{if } i=j \mbox{ or } i=p(j),\\
		0 & \mbox{otherwise}.
	\end{cases}$$
	The theorems state that if we consider $B:\Z^{|\I|} \to \Z^{|\I|}$, then  $K_1(C^*(E))\cong \ker (I-B^t)$ and $K_0(C^*(E))\cong {\rm coker} (I-B^t)$. 
	
	Let us observe that setting $\B:=I-B^t$ we have
	$$\B(i,j) = \begin{cases}
		-1 & \mbox{if } j=p(i),\\
		0 & \mbox{otherwise}.
	\end{cases}$$
So the only non-zero terms in the matrix $\B$ will be those of the form $\B(i,p(i))$. This implies that for $x=(x_j)_{j\in \I}\in \ker \B$ we have 
	$$0 = (\B x)_i = \sum_{j\in \I} \B(i,j)x_j = - x_{p(i)}.$$
	Since each vertex is a parent, hence $x=0$ and so $K_1(C^*(E))$ is trivial. 
	
	We now turn to study the cokernel of $\B$. Note that the matrix $\B$ will always have the first row zero. Let $n_i=|\CH_i|$, $i\in \I$, denotes the number of children of the $i$-th vertex. We will let $\{e_i : i \in \I \}$ denote the standard basis of $\Z^\I$.  Then $\B e_i = -\sum_{j \in \CH_i} e_j$. We write
	\begin{align*}
	\Z^\I &= \Z e_\e \oplus \bigoplus_{i \in \I} \Z^{\CH_i} \\
	\B(\Z^\I) &= 0 \oplus \bigoplus_{i \in \I} \Z (\sum_{j \in \CH_i} e_j) \\
	\Z^\I / \B(\Z^\I) &\cong \Z \oplus \bigoplus_{i \in \I} \Z^{|\CH_i|} / {\Z (1,\ldots,1)} \\
	&\cong \Z \oplus \bigoplus_{i \in \I} \Z^{n_i - 1} \\
	&\cong \Z^{1 + \sum_{i \in \I} (n_i - 1)}.
	\end{align*}
This shows that $K_0(C^*(E))\cong {\rm coker} (\B) = \Z^{p_0}$, where $p_0=1+\sum_{i\in \I}(n_i-1)\in \N_1\cup\{\infty\}$.
			
Since the $K$-theory passes through the full corners, the statement follows from Corollary \ref{cor_full_corner} in case $\I$ is linearily ordered (then $\sum_{i\in \I}(n_i-1)=0$).  
			
By Theorem \ref{thm_exel_laca}\eqref{thm_exel_laca_two} we have an essential unital extension
\[
0 \to \mathcal{K} \to \A(\I) \to \O_M \to 0.
\]
By Theorem \ref{thm_full_corner} we know that $\O_M$ is $*$-isomorphic to a full corner of $C^*(E)$. Therefore $K_1(\O_M) = 0 = K_1(\mathcal{K})$, and $K_0(\O_M) \cong \Z^{p_0}$. The six-term exact sequence of $K$-theory then reduces to a short exact sequence in $K_0$:
\[
0 \to \Z \to K_0(\A(\I)) \to \Z^{p_0} \to 0.
\]
Since the quotient group is free abelian, this sequence splits. Therefore $K_0(\A(\I)) \cong \Z \oplus \Z^{p_0} = \Z^p$, where $p = 1 + p_0 = 2+\sum_{i\in \I}(n_i-1)$.
		\end{proof}
		
\begin{rem}\label{rem_unique}
	It follows from Theorem \ref{thm k theory} that the $K_0$-group of $\mathcal O_M$ is free abelian, and the $K_1$-group is trivial. Then the universal coefficient theorem implies that Ext$(\mathcal O_M)$ is trivial (\cite{brown}). Therefore there is only one essential unital extension of $\mathcal O_M$ by $\CK$. Hence when $\I$ is not linearily ordered, Corollary  \ref{thm_full_corner} states that $\A(\I)$ is $*$-isomorphic to the \emph{unique} essential unital extension of $\O_M$ {by $\CK$}. 
\end{rem}

\subsection*{AI statement}
All the results and proofs described in the paper were obtained without use of any LLM model. 
		

	\end{document}